\documentclass[a4paper,11pt]{amsart}
\usepackage[all]{xy}
\usepackage{mathtools}
\usepackage{graphicx}
\usepackage{tikz}
\usepackage[left=2.5cm, top=2.8cm, bottom=2.8cm, right=2.5cm]{geometry}
\usepackage{bm}

\newtheorem{theorem}{Theorem}[section]

\theoremstyle{definition}
\newtheorem{dfn}[theorem]{Definition}
\newtheorem{ex}[theorem]{Example}
\newtheorem{prop}[theorem]{Proposition}

\newtheorem{prob}[theorem]{Problem}

\theoremstyle{remark}
\newtheorem{rem}[theorem]{Remark}

\numberwithin{equation}{section}

\newcommand{\C}{\mathbb{C}}
\newcommand{\R}{\mathbb{R}}

\newcommand{\Z}{\mathbb{Z}}

\renewcommand{\phi}{\varphi}

\newcommand{\Ker}{\operatorname{Ker}}

\newcommand{\mycomment}[1]{}

\def\0{ \boldsymbol{0} }
\newcommand{\kalmod}{ \mathrm{Kalmod} }

\def\Ker{ \mathrm{Ker} }

\usepackage{amssymb}
\usepackage{amsmath}
\usepackage{amsfonts}
\usepackage{amsthm}
\usepackage[active]{srcltx}

\begin{document}

\title[Topology of Kaliman modifications]{Topology of Kaliman modifications}

\author[M. Akagawa]{Masatomo Akagawa}
\address{Department of Mathematics, Graduate School of Science, Hokkaido University, 
North 10, West 8, Kita-ku, Sapporo, Hokkaido 060-0810, Japan}
\email{{\tt akagawa.masa57@gmail.com}}
\thanks{}

\author[N. Kasuya]{Naohiko Kasuya}
\address{Department of Mathematics, Faculty of Science, Hokkaido University, 
North 10, West 8, Kita-ku, Sapporo, Hokkaido 060-0810, Japan}
\email{{\tt nkasuya@math.sci.hokudai.ac.jp}}

\author[S. Sugawara]{Sakumi Sugawara}
\address{Department of Mathematics, Faculty of Science, Hokkaido University, 
North 10, West 8, Kita-ku, Sapporo, Hokkaido 060-0810, Japan}
\email{{\tt sugawaras@math.sci.hokudai.ac.jp}}
\thanks{}

\subjclass[2020]{Primary 57R65; Secondary 14R10}

\date{December 7, 2026.}

\dedicatory{}

\keywords{}

\begin{abstract}
A Kaliman modification is an operation that produces a new complex algebraic variety from a given one by means of a blow-up, and provides an effective method for constructing contractible algebraic varieties. In this paper, we study Kaliman modifications from the viewpoint of differential topology. 
Let $M$ be a smooth complex algebraic variety of dimension $n$, $F\subset M$ an irreducible hypersurface, and $a\in F$ a smooth point. 
We give an explicit differential-topological description of Kaliman modifications as $2$-handle attachments, using the standard handle decomposition of $\overline {\C P^n}$ associated with a blow-up. 
When $M=\C^2$, combining this description with a result of the third author, we give a method for constructing a Kirby diagram of $\kalmod(M,F,a)$ as a $4$-manifold. As an application, we obtain a simple Kirby diagram for the tom Dieck--Petrie surface $A_{2,3}$, a well-known contractible algebraic surface.
\end{abstract}

\maketitle


\section{Introduction}

Kaliman \cite{kaliman} introduced an operation on complex algebraic varieties now known as a Kaliman modification. Let $M$ be a smooth complex algebraic variety of dimension $n$, let $F$ be an irreducible hypersurface in $M$, and let $a$ be a smooth point of $F$. Blow up $M$ at $a$, and remove the proper transform of $F$. The resulting smooth algebraic variety is called the Kaliman modification of $(M,F,a)$ and is denoted by $\kalmod(M,F,a)$. If $M$ is an affine algebraic variety satisfying $H^1(M;\Z)=H^2(M;\Z)=0$, then standard facts concerning algebraic line bundles and divisors imply that $\kalmod(M,F,a)$ is also affine (Proposition~\ref{kalimanaffine}). It is also known that, if $F$ is a topological manifold and is acyclic, then $\kalmod(M,F,a)$ is contractible if and only if $M$ is contractible (Proposition~\ref{kalimancontractible}). Thus, Kaliman modifications provide a particularly effective method for constructing contractible algebraic varieties.

Indeed, using this operation, Kaliman constructed examples of algebraic varieties that are diffeomorphic but not biholomorphic to $\C^n$ for $n\geq 3$ (Example~\ref{kalimanexotic}). 
Another important example of a Kaliman modification is the tom Dieck--Petrie surface
$A_{p,q}$, where $p, q \geq 2$ and $p$ and $q$ are coprime, 
which is a well-known contractible algebraic surface (Example~\ref{tomdieckpetriesurfaces}).

Moreover, McLean applied Kaliman's results to construct exotic Stein structures on $\R^{2n}$ for $n\geq 3$. In \cite{mclean}, he constructed countably infinitely many exotic finite-type Stein structures on $\R^{2n}$ for $n\geq 4$ (Example~\ref{mcleanexotic}), while in \cite{mcleanthesis} he constructed an exotic Stein structure of non-finite type on $\R^6$. Thus, Kaliman modifications provide an important tool in both algebraic and symplectic geometry for constructing nonstandard geometric structures on $\R^{2n}$.

In this paper, we study Kaliman modifications from the viewpoint of differential topology.
McLean \cite{mclean} observed that a Kaliman modification can be regarded as a $2$-handle attachment to the complement of a hypersurface.
We give an explicit description of this handle attachment in terms of the standard handle decomposition of $\overline{\C P^n}$. 
We first analyze the basic example $\kalmod(\C^n,\{z_n=0\},\0)$, which is biholomorphic to $\C^n$.
The complement $\C^n-\{z_n=0\}$ has a handle decomposition consisting of a $0$-handle and a $1$-handle, and the Kaliman modification is obtained by attaching a canceling $2$-handle.
By examining the standard handle decomposition of $\overline{\C P^n}$ associated with the blow-up at the origin, we explicitly identify this $2$-handle.
The same local description applies at any smooth point of an irreducible hypersurface, yielding a general description of Kaliman modifications as $2$-handle attachments (Theorem~\ref{kaliman2handle}).

In complex dimension $2$, the third author \cite{sugawara} has developed a method for constructing handle decompositions and Kirby diagrams of complements of algebraic curves in $\C^2$ (Section~3).
Combining this method with our explicit description of the $2$-handle attachment, we determine how to modify a Kirby diagram of $\C^2-C$ to obtain a Kirby diagram of $\kalmod(\C^2,C,a)$.
Our main result is the following theorem. 

\begin{theorem}\label{main1}
Let $C$ be an irreducible algebraic curve in $\C^2$, and let $a$ be a smooth point of $C$. A Kirby diagram of the complex surface $\kalmod(\C^2,C,a)$ is obtained from the Kirby diagram of $\C^2-C$ constructed by the method of Section~\ref{comphandledecom} by adding a $(-1)$-framed meridian of the dotted circle representing one of the $1$-handles.
\end{theorem}

As a corollary of Theorem~\ref{main1}, we obtain another proof of the contractibility of the tom Dieck--Petrie surfaces $A_{p,q}$ (Section~\ref{tdpscontractible}). We also explicitly describe, in the Kirby diagram of $A_{p,q}$ obtained from Theorem~\ref{main1}, how to form a canceling pair consisting of a $1$-handle and a $2$-handle and eliminate the pair from the diagram (Proposition~\ref{handlecancelofApq}). Applying this procedure, we further obtain a simple Kirby diagram of $A_{2,3}$ (Figures~\ref{cancelof23first} and~\ref{cancelof23second}). \\

This paper is organized as follows.
In Section~2, we review blow-ups and Kaliman modifications, and give an explicit description of a Kaliman modification as a $2$-handle attachment. 
In Section 3, we review the method developed by the third author for constructing Kirby diagrams of the complements of algebraic curves in $\mathbb C^2$.
In Section 4, we combine Theorem~\ref{kaliman2handle} with the method reviewed in Section 3 to prove the main theorem, and then apply it to the tom Dieck--Petrie surfaces.
In Section 5, we propose several problems for future research.
This paper is based on part of the master's thesis of the first author.

\section{Blow-ups and Kaliman modifications}

\subsection{Blow-ups}

For an integer $n \geq 2$, define a submanifold $\widetilde{\C^n}$ of $\C^n \times \C P^{n-1}$ by
\begin{equation*}
\widetilde{\C^n}
=
\{(\lambda x,[x])\in \C^n\times \C P^{n-1}
\mid x\in \C^n-\{\0\},\ \lambda\in \C\}.
\end{equation*}
Let
$\pi_1\colon \widetilde{\C^n}\to\C^n$
and
$\pi_2\colon \widetilde{\C^n}\to\C P^{n-1}$
denote the projections onto the first and second factors, respectively.
First, considering the fibers of $\pi_1$, we see that ${\pi_1}^{-1}(a)=\{(a,[a])\}$ if $a\neq \0$, whereas 
\[
{\pi_1}^{-1}(\0)=\{\0\}\times\C P^{n-1}.
\]
Hence, in particular, the restricted map
\[
\pi_1|_{\widetilde{\C^n}-{\pi_1}^{-1}(\0)}
\colon
\widetilde{\C^n}-{\pi_1}^{-1}(\0)
\longrightarrow
\C^n-\{\0\}
\]
is biholomorphic.
On the other hand, $\pi_2$ is a holomorphic line bundle over $\C P^{n-1}$, which is called the {\bf tautological line bundle}.
The zero section of this line bundle coincides with
${\pi_1}^{-1}(\0)=\{\0\}\times\C P^{n-1}$.

\begin{dfn}[Blow-up]
Let $M$ be an $n$-dimensional complex manifold and fix a point $a\in M$.
For a sufficiently small open ball $B^{2n}_\varepsilon\subset\C^n$ of radius $\varepsilon>0$ centered at the origin $\0$, take a holomorphic embedding
$
\varphi\colon B^{2n}_\varepsilon\to M
$
such that $\varphi(\0)=a$.
Let 
$
\widetilde{\C^n}_\varepsilon:=\pi_1^{-1}(B_\varepsilon^{2n}).
$ 
Then, by gluing via
\[
\psi\coloneqq
\varphi\circ
\pi_1|_{\widetilde{\C^n}_\varepsilon-{\pi_1}^{-1}(\0)},
\]
we obtain a new complex manifold
\begin{equation*}
\widetilde{M}
\coloneqq
(M-\{a\})\cup_\psi\widetilde{\C^n}_\varepsilon.
\end{equation*}
The manifold $\widetilde{M}$ is called the {\bf blow-up} of $M$ at the point $a\in M$. 
Let
\[
\pi_1'\colon\widetilde{M}\to M
\]
denote the natural projection induced by the identity map on $M-\{a\}$ and the restriction of $\varphi \circ \pi_1$ to
$\widetilde{\C^n}_\varepsilon$.
As with $\widetilde M$, the map $\pi_1'$ is also called the blow-up of $M$ at $a$, and
$(\pi_1')^{-1}(a)$ is called the {\bf exceptional divisor}. 
Furthermore, for an analytic subvariety $F\subset M$ containing $a$, the closure
\[
\overline{(\pi_1')^{-1}(F-\{a\})}
\]
is called the {\bf proper transform} of $F$.
\end{dfn}

\begin{ex}[The blow-up of $\C^n$ at the origin]
The blow-up of $\C^n$ at the origin is precisely $\widetilde{\C^n}$, or equivalently the map $\pi_1$.
We now describe two different viewpoints on the blow-up $\widetilde{\C^n}$. 

First, recall that
\[
\pi_1|_{\widetilde{\C^n}-{\pi_1}^{-1}(\0)}
\colon
\widetilde{\C^n}-{\pi_1}^{-1}(\0)
\to
\C^n-\{\0\}
\]
is biholomorphic and that the zero section of the tautological line bundle $\pi_2$ coincides with
\[
{\pi_1}^{-1}(\0)\cong\C P^{n-1}.
\]
Thus one may regard the blow-up $\widetilde{\C^n}$ as the manifold obtained from $\C^n$ by removing the origin $\0$ and inserting the zero section of the tautological line bundle.
This is the first viewpoint. 

On the other hand, the blow-up of $\C^n$ at the origin is diffeomorphic to $\overline{\C P^n}$ minus one point,
where $\overline{\C P^n}$ is the manifold $\C P^n$ equipped with the orientation opposite to its natural complex orientation. 
Indeed, define a map
$$\Phi\colon\overline{\C P^n}-\{p_0\}\to\widetilde{\C^n}$$ 
by
\begin{equation*}
\Phi([z_1,\dots,z_n,z_{n+1}])
=
\left(
\frac{\overline{z_{n+1}}}
{|z_1|^2+\dots+|z_n|^2}
(z_1,\dots,z_n),
[z_1,\dots,z_n]
\right),
\end{equation*}
where
$p_0=[0,0,\ldots,1]$, 
then it is a diffeomorphism. 
Hence, the blow-up $\widetilde{\C^n}$ is topologically identified with $\overline{\C P^n}-\{p_0\}$. 
\end{ex}

\begin{ex}[A handle decomposition of $\C P^n$]\label{CPnhandles}
Consider the atlas
\[
\{(U_i,\psi_i)\mid i=1,2,\dots,n+1\}
\]
of $\C P^n$ given by
$U_i \coloneqq \{[z_1,\ldots,z_{n+1}]\mid z_i\neq0\}$ and  
$$\psi_i\colon U_i \to\C^n; 
[z_1,\ldots,z_{i-1},z_i,z_{i+1},\ldots,z_{n+1}]
\mapsto
\left(
\frac{z_1}{z_i},
\ldots,
\frac{z_{i-1}}{z_i},
\frac{z_{i+1}}{z_i},
\ldots,
\frac{z_{n+1}}{z_i}
\right).
$$
Let
\[
D\coloneqq
\{(w_1,w_2,\ldots,w_n)\in\C^n
\mid |w_i|^2\leq1\ (i=1,2,\ldots,n)\}.
\]
For $k=0,1,\ldots,n$, define
\[
h^{2k}=\psi_{n-k+1}^{-1}(D).
\]
Then these subsets give a handle decomposition of $\C P^n$ in which $h^{2k}$ is a $2k$-handle. 
For example, when $n=2$, we have
\begin{align*}
h^0\cap h^2
&=
\left\{
[z_1,z_2,z_3]\in\C P^2
\;\middle|\;
\left|\frac{z_1}{z_3}\right|\leq1,\
\left|\frac{z_2}{z_3}\right|\leq1,\
\left|\frac{z_1}{z_2}\right|\leq1,\
\left|\frac{z_3}{z_2}\right|\leq1
\right\}
\\
&=
\{
[z_1,z_2,z_3]\in\C P^2
\mid
|z_1|\leq|z_2|,\
|z_1|\leq|z_3|,\
|z_2|=|z_3|
\}
\\
&=
\left\{
\left[
\frac{z_1}{z_2},
1,
\frac{z_3}{z_2}
\right]
\in\C P^2
\;\middle|\;
\left|\frac{z_1}{z_2}\right|\leq1,\
\left|\frac{z_3}{z_2}\right|=1
\right\}
\\
&\cong
\{(w_1,w_2)\in\C^2
\mid |w_1|\leq1,\ |w_2|=1\}
\\
&\cong D^2\times S^1.
\end{align*}
Thus the $2$-handle $h^2$, whose core is
\[
\{(w_1,w_2)\in\C^2\mid w_1=0,\ |w_2|\leq1\},
\]
is attached to the $0$-handle $h^0$ along the attaching circle
\[
\{(w_1,w_2)\in\C^2\mid w_1=0,\ |w_2|=1\}.
\]
In this case, the attaching map
$
\psi_3\circ\psi_2^{-1}
\colon
\psi_2(h^0\cap h^2)
\to
\psi_3(h^0\cap h^2)
$
is given by
\begin{equation*}
\psi_3\circ{\psi_2}^{-1}(w_1,w_2)
=
(w_2^{-1}w_1,w_2^{-1}),
\end{equation*}
from which it follows that the framing coefficient is $1$. 
Define an orientation-reversing self-diffeomorphism
$
\phi\colon D\to D
$
by
\begin{equation*}
\phi(w_1,w_2,\ldots,w_n)
=
(\overline{w_1},w_2,\ldots,w_n).
\end{equation*}
Then
\[
\{(U_i,\phi\circ\psi_i)\mid i=1,2,\dots,n+1\}
\]
is an atlas for $\overline{\C P^n}$.
Hence the handles
$h^{2k}$, $k=0,1,\ldots,n$, also give a handle decomposition of
$\overline{\C P^n}$.
Note, however, that when $n=2$, the framing coefficient of the $2$-handle attachment becomes $-1$.
\end{ex}

\subsection{Kaliman modification}\label{kalimanmodification}

In this subsection, after recalling the definition, properties, and examples of Kaliman modifications, we discuss some observations needed for our main result.

\begin{dfn}[Kaliman modification]
Let $M$ be a smooth complex algebraic variety, let $F$ be an irreducible hypersurface in $M$, and let $a$ be a smooth point of $F$.
The {\bf Kaliman modification} of the triple $(M,F,a)$ is the variety
$\widetilde M-\widetilde F$, and is denoted by $\kalmod(M,F,a)$, 
where $\widetilde M$ is the blow-up of $M$ at $a$ and $\widetilde F$ is the proper transform of $F$.
\end{dfn}

The following propositions hold for Kaliman modifications.

\begin{prop}[\cite{kaliman}]\label{kalimanaffine}
Let $M$ be a smooth complex affine algebraic variety such that $$H^1(M;\Z)=H^2(M;\Z)=0.$$  
Then $\kalmod(M,F,a)$ is also affine. In particular, it is a Stein manifold of finite type. 
\end{prop}

\begin{prop}[\cite{kaliman}]\label{kalimancontractible}
Suppose that the irreducible hypersurface $F$ is a topological manifold and is acyclic.
Then $\kalmod(M,F,a)$ is contractible if and only if $M$ is contractible.
\end{prop}

For contractible Stein manifolds, the following result is known. 

\begin{prop}[{\cite[Corollary 2.30]{mclean}}]\label{Steindiffeo} 
Let $M$ be a contractible Stein manifold of complex dimension $n$. 
If $n\geq 3$ and $M$ is of finite type, then $M$ is diffeomorphic to $\R ^{2n}$. 
\end{prop}

\begin{ex}[\cite{kaliman}]\label{kalimanexotic}
Let $X$ be a smooth contractible algebraic surface of hyperbolic type, and let
$a$ be a point of $X\times\{0\}$.
By Propositions~\ref{kalimanaffine} and~\ref{kalimancontractible},
\[
\kalmod(X\times\C,X\times\{0\},a)
\]
is a contractible Stein manifold of finite type.
Hence, by Proposition~\ref{Steindiffeo}, it is diffeomorphic to $\R^6$.
On the other hand, Kaliman \cite{kaliman} proved that it is not biholomorphic to $\C^3$.
He also proved that, for every $n\geq 3$,
\[
\kalmod(X\times\C,X\times\{0\},a)\times\C^{n-3}
\]
is a Stein manifold that is diffeomorphic to $\C^n$ but not biholomorphic to it.
\end{ex}

\begin{ex}[tom Dieck--Petrie surfaces \cite{tomdieckpetrie}]
\label{tomdieckpetriesurfaces}
Let $p,q\geq 2$ be relatively prime integers.
Since the complex curve $\{x^p-y^q=0\}$ is homeomorphic
to $\C$ when $p$ and $q$ are coprime, Proposition~\ref{kalimancontractible} implies that
\[
A_{p,q}
\coloneqq
\kalmod(\C^2,\{x^p-y^q=0\},(1,1))
\]
is a contractible affine algebraic surface.
Moreover, $A_{p,q}$ is isomorphic, as an algebraic variety,
to the affine hypersurface in $\C^3$ defined by
\[
\frac{(xz+1)^p-(yz+1)^q-z}{z}=0,
\]
where the left-hand side is a polynomial in $x$, $y$, and $z$.
\end{ex}

\begin{ex}[\cite{mclean}]\label{mcleanexotic}
Let $f$ be a polynomial defined by 
\[
f(z_0,z_1,z_2,z_3)
\coloneqq
z_0^7+z_1^2+z_2^2+z_3^2. 
\]
Put $F\coloneqq f^{-1}(0)$ and take a smooth point $a\in F$. 
Since $S^7\cap F$ is homeomorphic to $S^5$, the hypersurface $F$ is a topological manifold homeomorphic to $\R^6$.
Therefore, by Propositions~\ref{kalimanaffine} and~\ref{kalimancontractible},
\[
K_4\coloneqq\kalmod(\C^4,F,a)
\]
is a contractible Stein manifold of finite type. 
Hence, by Proposition~\ref{Steindiffeo}, $K_4$ is diffeomorphic to $\R^8$.
For any $n\geq 4$, inductively define
\[
K_{n+1}
\coloneqq
\kalmod(K_n\times\C,K_n\times\{0\},(a_n,0)), 
\]
where $a_n \in K_n$. 
Then $K_n$ is a Stein manifold diffeomorphic to $\R^{2n}$, but its Stein structure is different from the standard Stein structure on $\C^n$; in other words, it is an exotic Stein structure. Furthermore, by joining several copies of $K_n$ by $1$-handles, one obtains infinitely many exotic Stein structures on $\R^{2n}$ for $n\geq 4$. This is proved by using symplectic homology to distinguish the resulting Stein structures.
\end{ex}

In this paper, we focus on the complex $2$-dimensional case, particularly when $M=\C^2$.
Since Proposition~\ref{Steindiffeo} does not apply in complex dimension $2$, we need to construct an explicit handle decomposition of $\kalmod(\C^2,F,a)$ to determine its diffeomorphism type.
To this end, we first examine the simplest example, namely, the case $M=\C^n$ and $F=\{z_n=0 \}$.

\begin{ex}[$\kalmod(\C^n,F\coloneqq\{z_n=0\},\0)$]
\label{KalmodCn}
Consider the blow-up
\[
\pi_1\colon\widetilde{\C^n}\to\C^n
\]
of $\C^n$ at the origin $\0$.
The proper transform $\widetilde F$ is given by
\begin{align*}
\widetilde F
&=
\overline{\pi_1^{-1}(F-\0)}
\\
&=
\overline{
\pi_1^{-1}
\bigl(
\{(z_1,\dots,z_{n-1},0)\neq\0\}
\bigr)
}
\\
&=
\{
(\lambda(z_1,\dots,z_{n-1},0),
[z_1,\dots,z_{n-1},0]) 
\mid
(z_1,\dots,z_{n-1})\neq\0,\
\lambda\in\C
\}
\\
&=
\pi_2^{-1}(\C P^{n-2}).
\end{align*}
Thus, noting that
\[
\C P^{n-1}\cong \C P^{n-2}\cup\C^{n-1},
\]
we obtain
\begin{equation*}
\kalmod(\C^n,F,\0)
=
\widetilde{\C^n}-\widetilde F
\cong
\C^{n-1}\times\C
=
\C^n.
\end{equation*}
\end{ex}

This example suggests that a Kaliman modification may be interpreted as an operation of attaching a $2$-handle to the complement $M-F$.
Indeed, removing $F$ (more precisely, a tubular neighborhood of $F$) from $\C^n$ corresponds to attaching a $1$-handle to a $0$-handle.
If a $2$-handle is attached to $\C^n-F$ along a circle in the $z_n$-plane, the $1$- and $2$-handles cancel each other, and the resulting manifold is again $\C^n$.

We first examine this $2$-handle attachment in more detail when $n=2$.
Inside the tautological line bundle, $\widetilde F$ is the fiber over the point $[1,0]\in\C P^1$. 
Consider its inverse image under the diffeomorphism $\Phi \colon \overline{\C P^2}-\{p_0\} \to \widetilde{\C ^2}$. 
Then we have 
$$\Phi ^{-1}(\widetilde{F})=\bar{F}-\{p_0\},$$
where $\bar{F}$ is the divisor in $\overline {\C P^2}$ defined by $z_2=0$. 
Set
\begin{align*}
\bar {F}_1
&\coloneqq
\{[z_1,0,z_3]\in\overline{\C P^2} \mid |z_1|\leq |z_3| \},\\
\bar {F}_2
&\coloneqq
\{
[z_1,0,z_3]\in\overline{\C P^2}
\mid |z_1|\geq |z_3| 
\} 
\end{align*}
so that $\bar{F}=\bar{F}_1\cup \bar{F}_2$. 
Recall from Example~\ref{CPnhandles} that the handle decomposition of
$\overline{\C P^2}$ may be taken as
\begin{align*}
h^0
&=
\{
[z_1,z_2,1]\in\overline{\C P^2}
\mid
|z_1|\leq1,\ |z_2|\leq1
\},
\\
h^2
&=
\{
[z_1,1,z_3]\in\overline{\C P^2}
\mid
|z_1|\leq1,\ |z_3|\leq1
\},
\\
h^4
&=
\{
[1,z_2,z_3]\in\overline{\C P^2}
\mid
|z_2|\leq1,\ |z_3|\leq1
\}.
\end{align*}
Then we obtain $\bar{F}_1=h^0\cap \bar{F}$ and $\bar{F}_2=h^4\cap \bar{F}$. 
Notice that the divisor $\{z_3=0\}\cong \C P^1$ in $\overline {\C P^2}$ is mapped by $\Phi $ to the zero section of $\widetilde{\C ^2}$, and blown down to $\0 \in \C^2$ by $\pi _1$. 
Since the union $h^2\cup h^4$ is a tubular neighborhood of this divisor after smoothing corners, 
its image under $\pi _1\circ \Phi $ is a $4$-ball in $\C ^2$ containing $\0$. 
Since $\pi _1\circ \Phi $ is a diffeomorphism away from the divisor $\{z_3=0\}$, 
the complement 
$$(\overline {\C P^2}-\{p_0\})-(h^2\cup h^4)=h^0-\{p_0\}$$ 
is diffeomorphic to $\C^2-B^4$ after smoothing corners. 
Thus, we obtain
\begin{align*}
\C^2-F &\cong \C^2-(F\cup B^4)\\
&=(\C^2-B^4)-F \\
&\cong (h^0-\{p_0\})-(\bar{F}_1-\{p_0\})\\
&=h^0-\bar{F}_1. 
\end{align*}
On the other hand, 
\begin{align*}
\widetilde{\C^2}-\widetilde{F} &\cong (\overline {\C P^2}-\{p_0\})-(\bar{F}-\{p_0\})\\
&=\overline {\C P^2}-(\bar{F}_1\cup \bar{F}_2) \\
&\cong \overline {\C P^2}-(\bar{F}_1\cup h^4)\\
&=(h^0-\bar{F}_1)\cup h^2. 
\end{align*}
Here we regard $h^4$ as a tubular neighborhood of $\bar{F}_2$ in $h^2\cup h^4$. 
Thus, $\kalmod (\C^2, F, \0)=\widetilde{\mathbb C^2}-\widetilde F$ is diffeomorphic to the manifold obtained from 
$\mathbb C^2-F$ by attaching the $2$-handle $h^2$ along a circle in the $z_2$-plane. 
By Example~\ref{CPnhandles}, the framing coefficient of this $2$-handle is $-1$.

The same argument applies to the general case $n\geq 2$. 
Notice that 
$$h^0\cup h^4\cup \cdots \cup h^{2n} \;\; \text{and} \;\; h^2\cup h^4\cup \cdots \cup h^{2n}$$ are 
tubular neighborhoods of the divisors $\bar{F}\coloneqq \{ z_n=0 \}$ and $\{z_{n+1}=0\}$ in $\overline {\C P^n}$, respectively. 
Set 
$$\bar{F}_1\coloneqq \{[z_1, \ldots , z_{n-1}, 0, 1]\in \overline {\C P^n} \mid |z_i|\leq 1, \; i=1, \ldots , n-1 \}, \; \;
\bar{F}_2\coloneqq \bar{F}- \mathrm{Int} (\bar{F}_1).$$
Then we have $\bar{F}_1=h^0\cap \bar{F}$ and $\bar{F}_2=(h^4\cup \cdots \cup h^{2n})\cap \bar{F}$. 
Since 
$$(\overline{\C P^n}-\{p_0\})-(h^2\cup h^4\cup \cdots \cup h^{2n})=h^0-\{p_0\}$$
is diffeomorphic to $\C^n-B^{2n}$, 
we obtain 
\begin{align*}
\C^n-F&\cong (\C^n-B^{2n})-F \cong (h^0-\{p_0\})-(\bar{F}_1-\{p_0\}) \cong h^0-\bar{F}_1, \\
\widetilde{\C^n}-\widetilde{F} &\cong \overline{\C P^n}-(\bar{F}_1\cup \bar{F}_2) 
\cong \overline{\C P^n}-(\bar{F}_1\cup h^4 \cup \cdots \cup h^{2n}) \cong (h^0-\bar{F}_1)\cup h^2 
\end{align*}
just as in the case $n=2$. Therefore, $\kalmod (\C^n, F, \0)=\widetilde{\mathbb C^n}-\widetilde F$ is diffeomorphic to the manifold obtained from $\mathbb C^n-F$ by attaching the $2$-handle $h^2$ along a circle in the $z_n$-plane.

Choose a holomorphic coordinate neighborhood $U$ of $a$ in which $$F\cap U=\{z_n=0\}.$$ 
The blow-up changes $M$ only inside $U$, and outside $U$ the complements before and after the modification are naturally identified. By the above local model, replacing $U-F$ with its Kaliman modification amounts to attaching the $2$-handle $h^2$. Gluing this local description to $M-U$ proves the following theorem.

\begin{theorem}\label{kaliman2handle}
The Kaliman modification
$\kalmod(M,F,a)$
is diffeomorphic to the manifold obtained from the complement
$M-F$
by attaching a $2$-handle.
In particular, this $2$-handle corresponds to the $2$-handle in the handle decomposition of
$\overline{\C P^n}$
given in Example~\ref{CPnhandles}.
\end{theorem}

\section{Handle decompositions of complements of algebraic curves in $\C^2$}\label{comphandledecom}

Sugawara obtained a handle decomposition of the complement of an algebraic curve in $\C^2$ (\cite{sugawara}). In this section, we explain how this handle decomposition and the corresponding Kirby diagram are obtained. For details, we refer the reader to the original paper.

\subsection{Preliminaries}\label{prepforcomphandledecom}

Write $(x,y)$ for the coordinates on $\C^2$. Let $f(x,y)$ be a reduced complex polynomial of degree $n$ whose $y^n$-coefficient is nonzero, and consider the algebraic curve
\[
C \coloneqq \{(x,y)\in \C^2 \mid f(x,y)=0\}
\]
together with its complement $\C^2-C$. Consider the projection onto the first factor
\begin{equation*}
\pi \colon \C^2 \to \C;\qquad (x,y)\mapsto x,
\end{equation*}
and for each $x\in\C$, set
\[
L_x\coloneqq \pi^{-1}(x).
\]
Let $X\subset\C$ be the set of all points $p\in\C$ such that the fiber $L_p$ either contains a singular point of $C$ or is tangent to $C$. By perturbing the direction of the projection $\pi$, we may assume that, for each $p\in X$, the fiber $L_p$ either contains exactly one singular point of $C$ or is tangent to $C$ at exactly one point, but not both. The set $X$ is finite, and we label its elements as
\begin{equation*}
X=\{p_1,p_2,\dots,p_N\}.
\end{equation*}
Then the following proposition holds (see \cite[Lemma 4.3.5]{dimca}).

\begin{prop}
The restriction
\[
\pi \colon \C^2-(C\cup\pi^{-1}(X))\to \C-X
\]
has the structure of a locally trivial fibration whose fiber is the complex plane with $n$ points removed.
\end{prop}

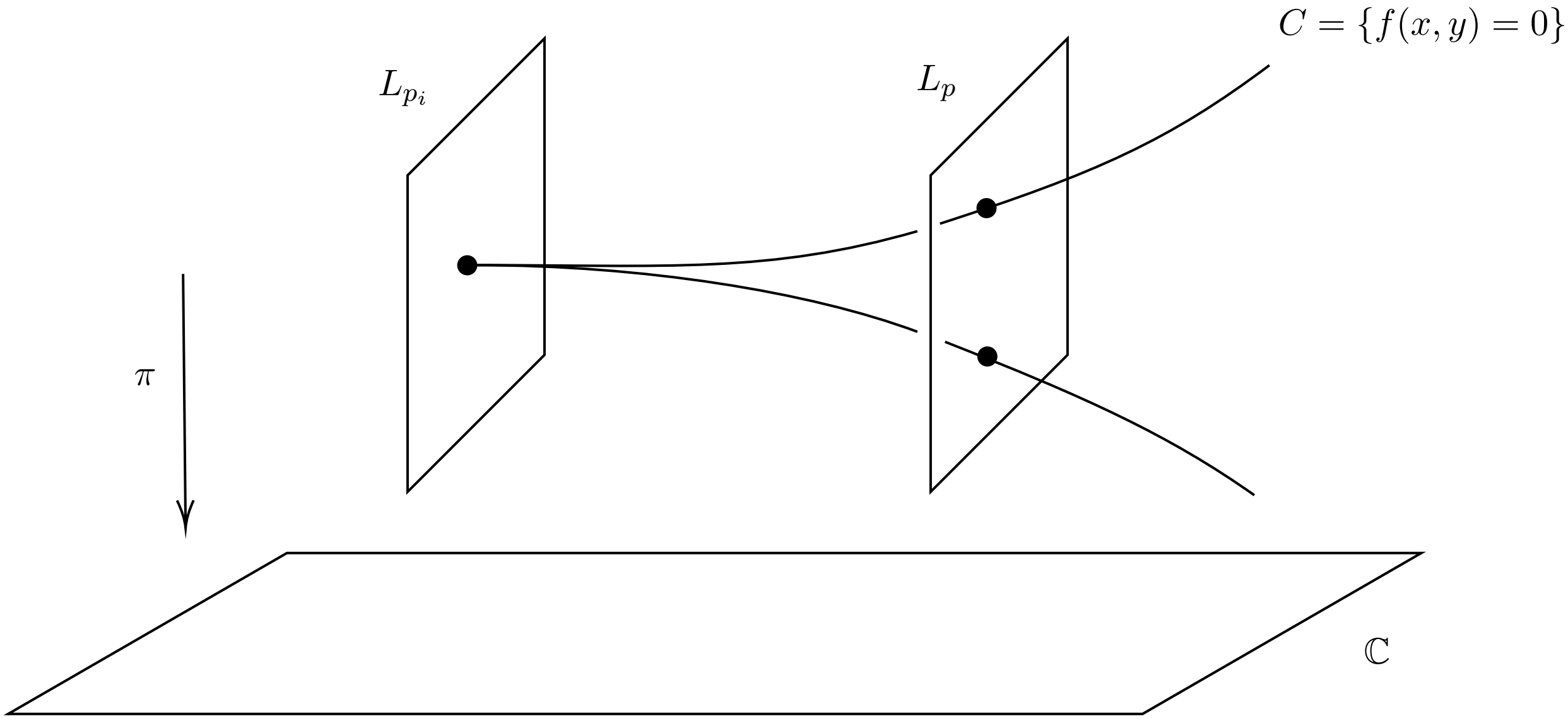
\begin{figure}
\centering

\tikzset{every picture/.style={line width=0.75pt}} 

\begin{tikzpicture}[x=0.75pt,y=0.75pt,yscale=-1,xscale=1]

\draw  [line width=0.75]  (179.3,223) -- (630.4,223) -- (519.55,287) -- (68.45,287) -- cycle ;
\draw   (227.28,72.79) -- (281.72,18.34) -- (281.72,144.21) -- (227.28,198.66) -- cycle ;
\draw   (435.28,72.79) -- (489.72,18.34) -- (489.72,144.21) -- (435.28,198.66) -- cycle ;
\draw    (138,112) -- (138.98,211) ;
\draw [shift={(139,213)}, rotate = 269.43] [color={rgb, 255:red, 0; green, 0; blue, 0 }  ][line width=0.75]    (10.93,-3.29) .. controls (6.95,-1.4) and (3.31,-0.3) .. (0,0) .. controls (3.31,0.3) and (6.95,1.4) .. (10.93,3.29)   ;
\draw    (254.5,108.5) .. controls (330.5,108.5) and (371,112) .. (430,95) ;
\draw    (254.5,108.5) .. controls (320.5,108.5) and (387,119) .. (430,135) ;
\draw    (439,92) .. controls (501,72) and (530,59) .. (570,29) ;
\draw    (441,139) .. controls (497,161) and (530,176) .. (564,200) ;
\draw  [draw opacity=0][fill={rgb, 255:red, 0; green, 0; blue, 0 }  ,fill opacity=1 ] (461,85.77) .. controls (461,85.79) and (461,85.81) .. (461,85.83) .. controls (461,87.77) and (459.43,89.33) .. (457.5,89.33) .. controls (455.57,89.33) and (454,87.77) .. (454,85.83) .. controls (454,83.9) and (455.57,82.33) .. (457.5,82.33) .. controls (459.41,82.33) and (460.97,83.87) .. (461,85.77) -- (457.5,85.83) -- cycle ; \draw   (461,85.77) .. controls (461,85.79) and (461,85.81) .. (461,85.83) .. controls (461,87.77) and (459.43,89.33) .. (457.5,89.33) .. controls (455.57,89.33) and (454,87.77) .. (454,85.83) .. controls (454,83.9) and (455.57,82.33) .. (457.5,82.33) .. controls (459.41,82.33) and (460.97,83.87) .. (461,85.77) -- cycle ;  
\draw  [fill={rgb, 255:red, 0; green, 0; blue, 0 }  ,fill opacity=1 ] (454.33,144.83) .. controls (454.33,142.9) and (455.9,141.33) .. (457.83,141.33) .. controls (459.77,141.33) and (461.33,142.9) .. (461.33,144.83) .. controls (461.33,146.77) and (459.77,148.33) .. (457.83,148.33) .. controls (455.9,148.33) and (454.33,146.77) .. (454.33,144.83) -- cycle ;
\draw  [draw opacity=0][fill={rgb, 255:red, 0; green, 0; blue, 0 }  ,fill opacity=1 ] (254.5,108.5) .. controls (254.5,108.52) and (254.5,108.54) .. (254.5,108.56) .. controls (254.5,110.49) and (252.93,112.06) .. (251,112.06) .. controls (249.07,112.06) and (247.5,110.49) .. (247.5,108.56) .. controls (247.5,106.63) and (249.07,105.06) .. (251,105.06) .. controls (252.91,105.06) and (254.47,106.6) .. (254.5,108.5) -- (251,108.56) -- cycle ; \draw   (254.5,108.5) .. controls (254.5,108.52) and (254.5,108.54) .. (254.5,108.56) .. controls (254.5,110.49) and (252.93,112.06) .. (251,112.06) .. controls (249.07,112.06) and (247.5,110.49) .. (247.5,108.56) .. controls (247.5,106.63) and (249.07,105.06) .. (251,105.06) .. controls (252.91,105.06) and (254.47,106.6) .. (254.5,108.5) -- cycle ;  

\draw (117,148.4) node [anchor=north west][inner sep=0.75pt]    {$\pi $};
\draw (214,29.4) node [anchor=north west][inner sep=0.75pt]    {$L_{p_{i}}$};
\draw (428,27.4) node [anchor=north west][inner sep=0.75pt]    {$L_{p}$};
\draw (606,255.4) node [anchor=north west][inner sep=0.75pt]    {$\mathbb{C}$};
\draw (572,4.4) node [anchor=north west][inner sep=0.75pt]    {$C=\{f( x,y) =0\}$};
\end{tikzpicture}
\caption{$\pi \colon \C^2 \to \C$}
\label{figofpi}
\end{figure}

Let $D\subset\C$ be a sufficiently large disk containing $X$. Take a small  open regular neighborhood $\nu(C)$ of $C$ in $\C^2$ and a disk $D_y\subset\C$ in the fiber direction so that
\[
L_p\cap \nu(C)\subset \{p\}\times D_y
\]
for every $p\in D$. 
We also assume that $\nu (C)$ is generic so that the restriction of $\pi $ to the boundary $\partial \nu (C)$ is a stable map. 
Define
\[
M_0\coloneqq (D\times D_y)-\nu(C).
\]
Then $M_0$ is a compact real $4$-manifold with boundary whose interior is diffeomorphic to $\C^2-C$. We shall study a handle decomposition of $M_0$ below.

\subsection{$1$-handles}\label{sugawara1handle}

We first explain how the $1$-handles arise. For this purpose, we introduce the following notion.

\begin{dfn}[Non-intersecting arc system]
Let $s_1,s_2,\dots,s_k$ be arcs in $\C$. We call them a {\bf non-intersecting arc system} for $\{q_1,q_2,\dots,q_k\}\subset\C$ with base point $q_0$ if they satisfy the following conditions:
\begin{itemize}
\item Each $s_i$ smoothly connects $q_0$ to $q_i$.
\item If $i\neq j$, then $s_i\cap s_j=\{q_0\}$.
\end{itemize}
\end{dfn}

\begin{figure}
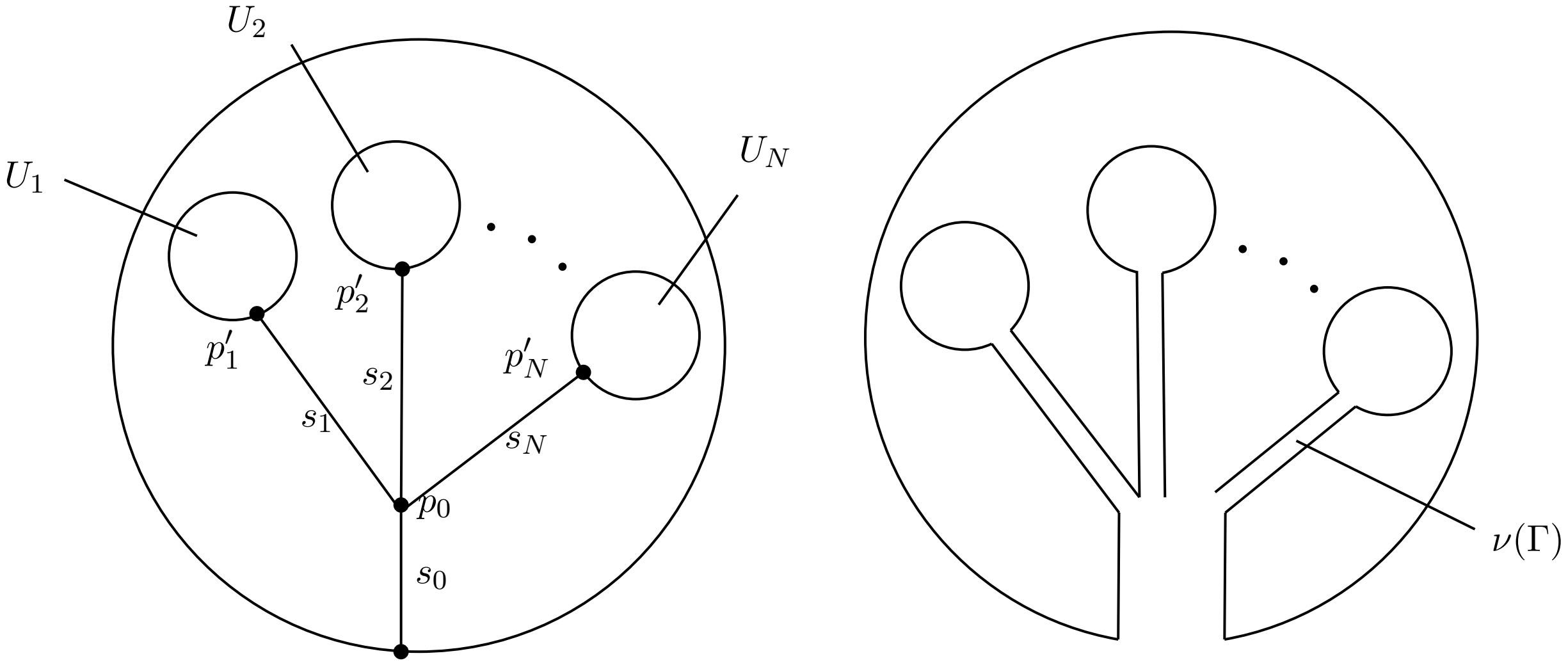


\tikzset{every picture/.style={line width=0.75pt}} 


\caption{The non-intersecting arc system, $\Gamma$, and $\nu(\Gamma)$}
\label{figofnias}
\end{figure}

We now set up the situation shown in Figure~\ref{figofnias} on $D$. For each $p_i\in X$, take a sufficiently small disk $U_i\subset D$ containing $p_i$. Fix a point $p_i'\in\partial U_i$ and a point $p_0\in D-X$, and choose arcs
\[
s_1,s_2,\dots,s_N.
\]
Furthermore, add an arc $s_0$ joining $p_0$ to a point on $\partial D$, and fix a non-intersecting arc system
\[
s_0,s_1,\dots,s_N.
\]
We use the following notation:
\begin{itemize}
\item $\Gamma\coloneqq \bigcup_{i=0}^N s_i$,
\item $\nu(s_i)$: a sufficiently small tubular neighborhood of $s_i$ $(i=0,1,\dots,N)$,
\item $\nu(\Gamma)\coloneqq \bigcup_{i=0}^N \nu(s_i)\cup \bigcup_{i=1}^N U_i$,
\item $\pi_0\coloneqq \pi|_{M_0}\colon M_0\to D$,
\item $M_1\coloneqq \pi_0^{-1}(D-\nu(\Gamma))$,
\item $D_n$: the surface obtained from $D^2$ by removing $n$ sufficiently small disks.
\end{itemize}

Since $D-\nu(\Gamma)$ is diffeomorphic to $D^2$, and in particular is contractible, the restriction
\[
\pi_0|_{M_1}\colon M_1\to D-\nu(\Gamma)
\]
is a trivial fiber bundle with fiber $D_n$. Hence we obtain the following proposition.

\begin{prop}\label{sugawara1handleprop}
The manifold $M_1$ is diffeomorphic to the manifold obtained from the $4$-ball $D^4$ by attaching $n$ $1$-handles.
\end{prop}

The manifold
\[
M_1\cup\bigl(((D-\nu(\Gamma))\times D_y)\cap \nu(C)\bigr)
=
(D-\nu(\Gamma))\times D_y
\]
is diffeomorphic to $D^4$, and the desired Kirby diagram will be drawn on its boundary. The removed manifold
\[
((D-\nu(\Gamma))\times D_y)\cap \nu(C)
\]
may be regarded as a disjoint union of $2$-handles attached to $M_1$. Removing these $2$-handles corresponds to attaching $1$-handles. In this description, the dotted circles representing the $1$-handles arise as the belt spheres of the removed $2$-handles.

In the present situation, these belt spheres are
\[
\pi^{-1}(\partial(D-\nu(\Gamma)))\cap C.
\]
They form an unlink, but when drawing the Kirby diagram it is necessary to encode the monodromy around the singular points, namely, the braid monodromy. We shall examine this in detail in Example~\ref{handledecomof23}.

For each $i\geq1$, consider the loop obtained by concatenating $s_i$, $\partial U_i$ oriented counterclockwise, and $s_i^{-1}$, and let
\[
\gamma_i\in \pi_1(\C-X,p_0)
\]
be the corresponding element. Considering the fibration $\pi$ over $\gamma_i$, we obtain a self-homeomorphism of $L_{p_0}$ preserving $L_{p_0}\cap C$. This induces a group homomorphism
\begin{equation*}
\Phi\colon \pi_1(\C-X,p_0)\to B(L_{p_0},L_{p_0}\cap C).
\end{equation*}
Here, $B(L_{p_0},L_{p_0}\cap C)$ denotes the mapping class group of $L_{p_0}$ preserving $L_{p_0}\cap C$, and is isomorphic to the braid group $B_n$ on $n$ strands. The homomorphism $\Phi$ is called the braid monodromy of the algebraic curve.

\begin{rem}
When there are several singular points, the monodromies around all the singular points appear simultaneously when one goes around a large loop corresponding to $D$.
\end{rem}

\subsection{$2$-handles}\label{sugawara2handle}

In Section~\ref{sugawara1handle}, we saw that the $1$-handle attachments arise by considering the total space
\[
M_1=M_0-\pi_0^{-1}(\nu(\Gamma))
\]
of a trivial bundle. Thus, it remains to determine how
\[
\pi_0^{-1}(\nu(\Gamma))
\]
is attached. We shall see below that this corresponds to attaching $2$-handles. 

\begin{figure}
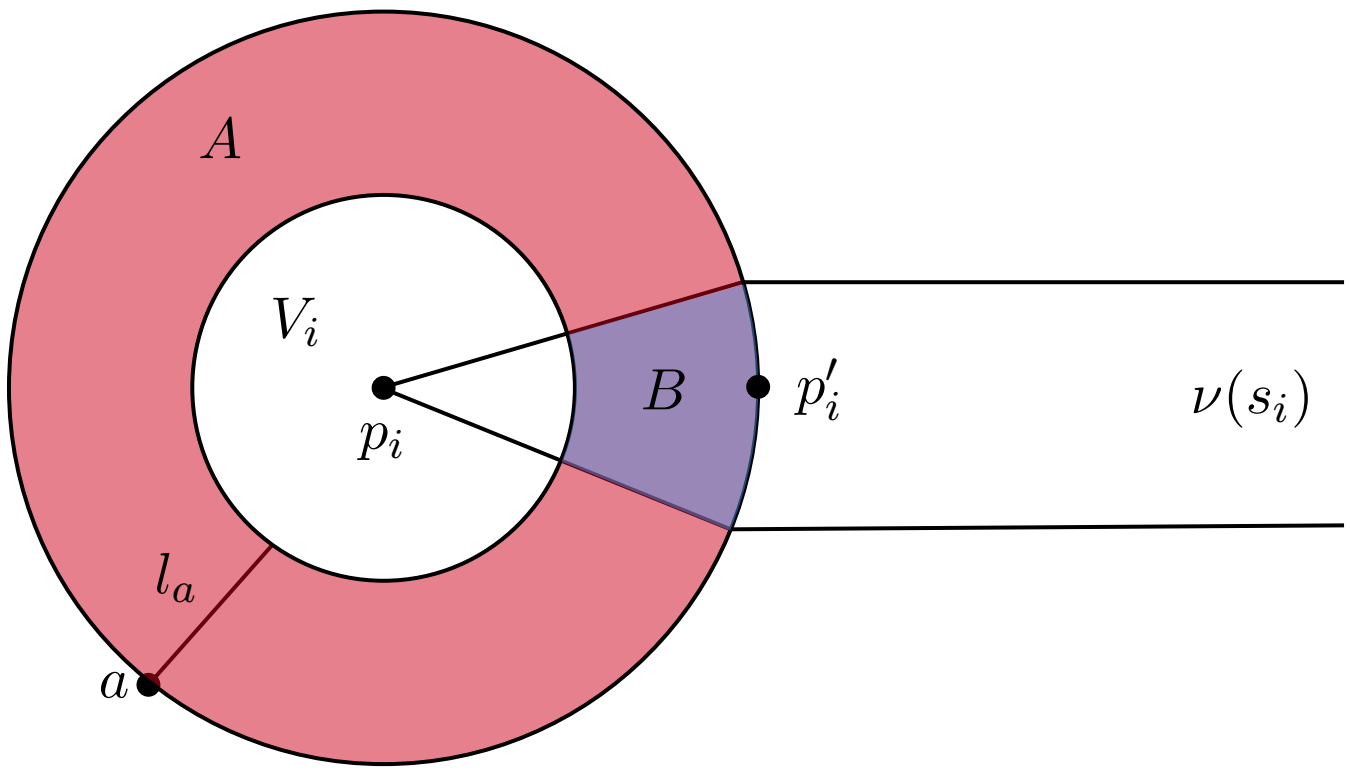


\centering

\tikzset{every picture/.style={line width=0.75pt}} 

%

\caption{$V_i$, $A$ and $B$}
\label{figofvab}
\end{figure}

For each $p_i\in X$, let $q_i\in C\cap L_{p_i}$ be the unique point at which $L_{p_i}$ is tangent to $C$ or contains a singular point of $C$. Let $m_i$ denote the local intersection multiplicity of $C$ and $L_{p_i}$ at $q_i$.
Take a sufficiently small disk $V_i\subset U_i$ centered at $p_i$ such that
\[
\pi_0^{-1}(a)\cong D_{n-(m_i-1)}
\]
for every $a\in V_i$. For each $a\in\partial U_i$, let $l_a$ be the intersection of $\overline{U_i-V_i}$ with the line segment joining $a$ to $p_i$. Set
\[
A=\bigcup_{a\in\partial U_i-\nu(s_i)} l_a,
\qquad
B=\overline{U_i-(A\cup V_i)}.
\]
Then the following proposition holds; see also Figure~\ref{figofvab}.

\begin{prop}
The manifold
\[
M_1\cup \pi_0^{-1}(A\cup V_i)
\]
is diffeomorphic to $M_1$.
\end{prop}

Set
\[
M_2=M_1\cup \pi_0^{-1}(A\cup V_i).
\]
After attaching $\pi_0^{-1}(B)$, it is clear that the subsequent attachment of each $\pi_0^{-1}(\nu(s_i))$ does not change the diffeomorphism type. Hence it remains only to study the attachment of $\pi_0^{-1}(B)$.

Now, we examine the restriction
\[
\pi_0|_{\partial M_0}
\]
as follows.
Let $S$ denote its critical value set. We can assume that the intersection $S\cap B$ is the disjoint union of $(m_i-1)$ intervals. 

\begin{figure}
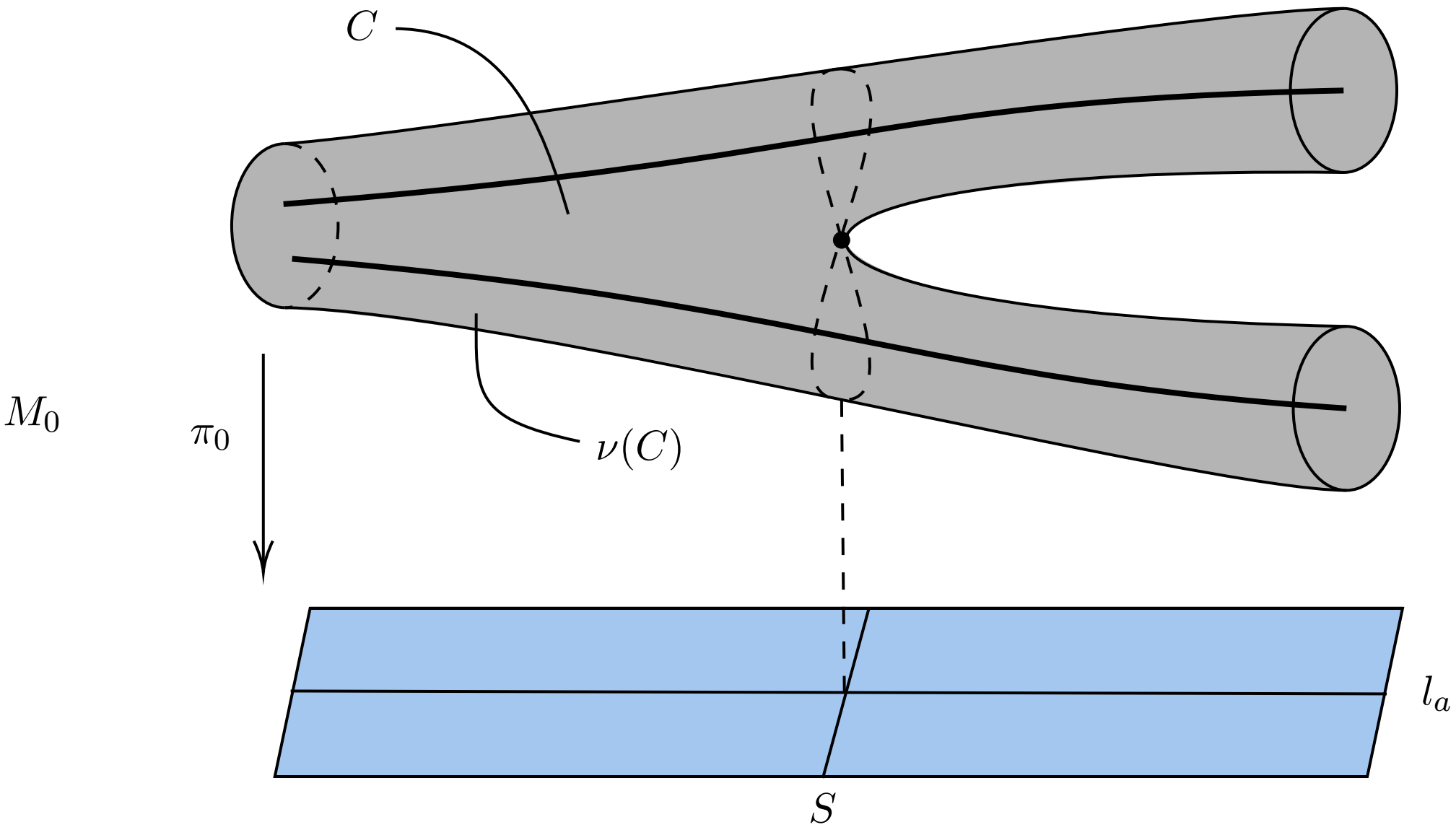

\centering

\tikzset{every picture/.style={line width=0.75pt}} 

%

\caption{$\partial M$ over $l_a$}
\label{figofbMonla}
\end{figure}

It is shown in \cite[Subsection 3.2]{sugawara} that the restriction $\pi_0 |_{\partial M_0}$ is a stable map which admits only indefinite folds as singularities. Moreover, there are $(m_i-1)$ critical points on $(\pi_0 |_{\partial M_0})^{-1} (l_a)$, and each locally forms a Morse singularity of index one.
Therefore,
\[
(\pi_0|_{\partial M_0})^{-1}(l_a)
\]
is locally as shown in Figure~\ref{figofbMonla}. Note that the region outside the shaded part corresponds to $M_0$.

\begin{figure}
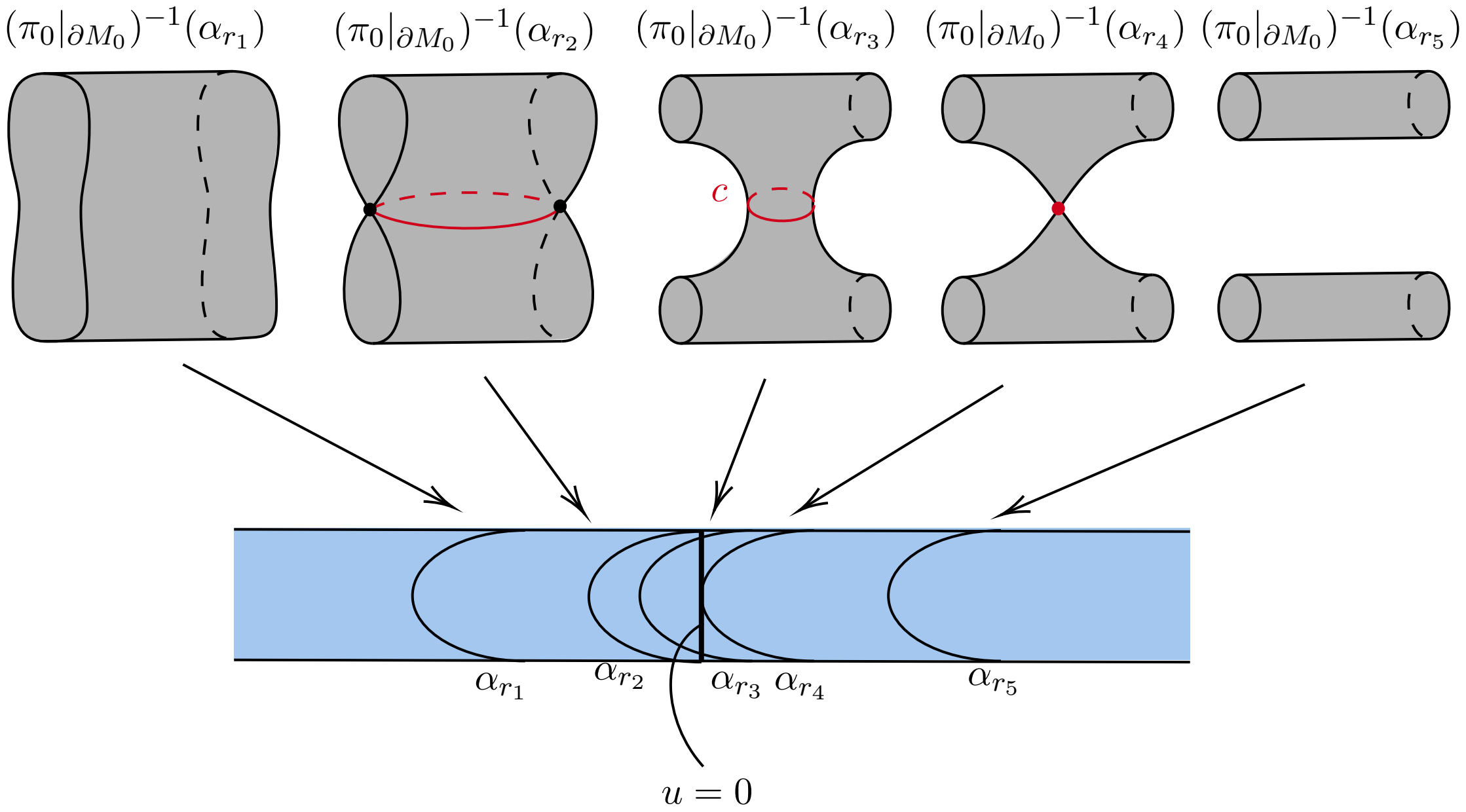

\centering

\tikzset{every picture/.style={line width=0.75pt}} 

%

\caption{$\partial M$ over $\alpha_r$}
\label{figofbMonalpha}
\end{figure}

We first consider the case $m_i =2$ to describe the handle attachments. 
Choose coordinates $(u,v)$ on $B$ so that
\[
S\cap B=\{(u,v)\mid u=0\},
\]
and define the curve $\alpha_r$ by
\[
\alpha_r
=
\{(u,v)\in B\mid u=v^2+r\}.
\]
We take $\alpha_r$ to be a curve rather than a straight line because the critical value set is $\{u=0\}$; unlike in the preceding case, simply taking a line in the $u$-direction would not reveal how the topology changes. Then, near $u=0$,
\[
(\pi_0|_{\partial M_0})^{-1}(\alpha_r)
\]
is locally as shown in Figure~\ref{figofbMonalpha}.

\begin{figure}
\centering

\tikzset{every picture/.style={line width=0.75pt}} 

\begin{tikzpicture}[x=0.75pt,y=0.75pt,yscale=-1,xscale=1]

\draw  [draw opacity=0][fill={rgb, 255:red, 180; green, 180; blue, 180 }  ,fill opacity=1 ] (378,156.5) .. controls (373,163) and (428,164) .. (422,156.5) .. controls (416,149) and (428,165) .. (442.3,164.5) .. controls (456.6,164) and (456,195.5) .. (442.3,194.5) .. controls (428.6,193.5) and (366.93,196.5) .. (353.22,195.5) .. controls (339.52,194.5) and (341.45,164.5) .. (353.22,165.5) .. controls (365,166.5) and (383,150) .. (378,156.5) -- cycle ;
\draw  [draw opacity=0][fill={rgb, 255:red, 180; green, 180; blue, 180 }  ,fill opacity=1 ] (377.33,113.5) .. controls (371.4,106.4) and (429.67,104) .. (421.33,113.5) .. controls (413,123) and (429.6,102.45) .. (442.3,103.5) .. controls (455,104.55) and (456,72.45) .. (442.3,73.5) .. controls (428.6,74.55) and (368.2,74) .. (353.22,74.5) .. controls (338.25,75) and (344.2,109.2) .. (353.22,104.5) .. controls (362.25,99.8) and (383.27,120.6) .. (377.33,113.5) -- cycle ;
\draw  [draw opacity=0][fill={rgb, 255:red, 180; green, 180; blue, 180 }  ,fill opacity=1 ] (83,134) .. controls (84,155.5) and (115,151.5) .. (114,134) .. controls (113,116.5) and (127.6,103.45) .. (140.3,104.5) .. controls (153,105.55) and (154,73.45) .. (140.3,74.5) .. controls (126.6,75.55) and (64.93,74.45) .. (51.22,75.5) .. controls (37.52,76.55) and (39.45,106.55) .. (51.22,105.5) .. controls (63,104.45) and (82,112.5) .. (83,134) -- cycle ;
\draw  [draw opacity=0][fill={rgb, 255:red, 180; green, 180; blue, 180 }  ,fill opacity=1 ] (83,134) .. controls (81,115.5) and (109,122.5) .. (113,139.5) .. controls (117,156.5) and (127.6,166.5) .. (140.3,165.5) .. controls (153,164.5) and (154,196.5) .. (140.3,195.5) .. controls (126.6,194.5) and (64.93,197.5) .. (51.22,196.5) .. controls (37.52,195.5) and (39.45,165.5) .. (51.22,166.5) .. controls (63,167.5) and (85,152.5) .. (83,134) -- cycle ;
\draw  [draw opacity=0][fill={rgb, 255:red, 180; green, 180; blue, 180 }  ,fill opacity=1 ] (537.22,163.5) .. controls (551,162.5) and (614,162.5) .. (627.22,163.5) .. controls (640.45,164.5) and (638,192.5) .. (626.3,192.5) .. controls (614.6,192.5) and (549.45,193.5) .. (537.22,193.5) .. controls (525,193.5) and (523.45,164.5) .. (537.22,163.5) -- cycle ;
\draw  [draw opacity=0][fill={rgb, 255:red, 180; green, 180; blue, 180 }  ,fill opacity=1 ] (537.22,72.5) .. controls (551,71.5) and (614,71.5) .. (627.22,72.5) .. controls (640.45,73.5) and (638,101.5) .. (626.3,101.5) .. controls (614.6,101.5) and (549.45,102.5) .. (537.22,102.5) .. controls (525,102.5) and (523.45,73.5) .. (537.22,72.5) -- cycle ;
\draw    (140.3,104.5) .. controls (153.94,104.5) and (152.51,74.5) .. (140.3,74.5) ;
\draw  [dash pattern={on 4.5pt off 4.5pt}]  (140.3,74.5) .. controls (127.37,74.5) and (128.09,103) .. (140.3,104.5) ;
\draw   (41.45,90.5) .. controls (41.45,82.22) and (45.82,75.5) .. (51.22,75.5) .. controls (56.62,75.5) and (61,82.22) .. (61,90.5) .. controls (61,98.78) and (56.62,105.5) .. (51.22,105.5) .. controls (45.82,105.5) and (41.45,98.78) .. (41.45,90.5) -- cycle ;
\draw    (140.3,195.5) .. controls (153.94,195.5) and (152.51,165.5) .. (140.3,165.5) ;
\draw  [dash pattern={on 4.5pt off 4.5pt}]  (140.3,165.5) .. controls (127.37,165.5) and (128.09,194) .. (140.3,195.5) ;
\draw   (41.45,181.5) .. controls (41.45,173.22) and (45.82,166.5) .. (51.22,166.5) .. controls (56.62,166.5) and (61,173.22) .. (61,181.5) .. controls (61,189.78) and (56.62,196.5) .. (51.22,196.5) .. controls (45.82,196.5) and (41.45,189.78) .. (41.45,181.5) -- cycle ;
\draw    (51.22,196.5) -- (140.3,195.5) ;
\draw    (51.22,105.5) .. controls (94,105) and (93,166) .. (51.22,166.5) ;
\draw    (140.3,104.5) .. controls (104,105) and (105,165) .. (140.3,165.5) ;
\draw [color={rgb, 255:red, 208; green, 2; blue, 27 }  ,draw opacity=1 ]   (83,134) .. controls (83,143) and (114,144) .. (114,134) ;
\draw [color={rgb, 255:red, 208; green, 2; blue, 27 }  ,draw opacity=1 ] [dash pattern={on 4.5pt off 4.5pt}]  (83,134) .. controls (82,124) and (115,124) .. (114,134) ;
\draw    (51.22,75.5) -- (140.3,74.5) ;
\draw   (217,106.5) .. controls (217,100.7) and (226.85,96) .. (239,96) .. controls (251.15,96) and (261,100.7) .. (261,106.5) .. controls (261,112.3) and (251.15,117) .. (239,117) .. controls (226.85,117) and (217,112.3) .. (217,106.5) -- cycle ;
\draw [fill={rgb, 255:red, 74; green, 144; blue, 226 }  ,fill opacity=0.5 ]   (217,106.5) -- (217,159.5) ;
\draw [fill={rgb, 255:red, 74; green, 144; blue, 226 }  ,fill opacity=0.5 ]   (261,106.5) -- (261,159.5) ;
\draw    (217,159.5) .. controls (217,174) and (261,174) .. (261,159.5) ;
\draw  [dash pattern={on 4.5pt off 4.5pt}]  (217,159.5) .. controls (216,146) and (262,146) .. (261,159.5) ;
\draw [color={rgb, 255:red, 208; green, 2; blue, 27 }  ,draw opacity=1 ]   (217,134.5) .. controls (217,149) and (261,149) .. (261,134.5) ;
\draw [color={rgb, 255:red, 208; green, 2; blue, 27 }  ,draw opacity=1 ] [dash pattern={on 4.5pt off 4.5pt}]  (217,134.5) .. controls (216,121) and (262,121) .. (261,134.5) ;
\draw    (442.3,103.5) .. controls (455.94,103.5) and (454.51,73.5) .. (442.3,73.5) ;
\draw  [dash pattern={on 4.5pt off 4.5pt}]  (442.3,73.5) .. controls (429.37,73.5) and (430.09,102) .. (442.3,103.5) ;
\draw   (343.45,89.5) .. controls (343.45,81.22) and (347.82,74.5) .. (353.22,74.5) .. controls (358.62,74.5) and (363,81.22) .. (363,89.5) .. controls (363,97.78) and (358.62,104.5) .. (353.22,104.5) .. controls (347.82,104.5) and (343.45,97.78) .. (343.45,89.5) -- cycle ;
\draw    (442.3,194.5) .. controls (455.94,194.5) and (454.51,164.5) .. (442.3,164.5) ;
\draw  [dash pattern={on 4.5pt off 4.5pt}]  (442.3,164.5) .. controls (429.37,164.5) and (430.09,193) .. (442.3,194.5) ;
\draw   (343.45,180.5) .. controls (343.45,172.22) and (347.82,165.5) .. (353.22,165.5) .. controls (358.62,165.5) and (363,172.22) .. (363,180.5) .. controls (363,188.78) and (358.62,195.5) .. (353.22,195.5) .. controls (347.82,195.5) and (343.45,188.78) .. (343.45,180.5) -- cycle ;
\draw    (353.22,195.5) -- (442.3,194.5) ;
\draw    (353.22,104.5) .. controls (396,104) and (395,165) .. (353.22,165.5) ;
\draw    (442.3,103.5) .. controls (406,104) and (407,164) .. (442.3,164.5) ;
\draw [color={rgb, 255:red, 208; green, 2; blue, 27 }  ,draw opacity=1 ] [dash pattern={on 4.5pt off 4.5pt}]  (385,133) .. controls (384,123) and (417,123) .. (416,133) ;
\draw    (353.22,74.5) -- (442.3,73.5) ;
\draw    (378,156.5) .. controls (377,163) and (423.67,166.33) .. (422,156.5) ;
\draw  [dash pattern={on 4.5pt off 4.5pt}]  (378,156.5) .. controls (377,143) and (423,143) .. (422,156.5) ;
\draw  [dash pattern={on 4.5pt off 4.5pt}]  (377.33,113.5) .. controls (379.33,102.67) and (429,106.67) .. (421.33,113.5) ;
\draw    (377.33,113.5) .. controls (381.67,122) and (417.67,124) .. (421.33,113.5) ;
\draw [color={rgb, 255:red, 208; green, 2; blue, 27 }  ,draw opacity=1 ]   (385,133) .. controls (385,142) and (416,143) .. (416,133) ;
\draw    (626.3,101.5) .. controls (639.94,101.5) and (638.51,71.5) .. (626.3,71.5) ;
\draw  [dash pattern={on 4.5pt off 4.5pt}]  (626.3,71.5) .. controls (613.37,71.5) and (614.09,100) .. (626.3,101.5) ;
\draw   (527.45,87.5) .. controls (527.45,79.22) and (531.82,72.5) .. (537.22,72.5) .. controls (542.62,72.5) and (547,79.22) .. (547,87.5) .. controls (547,95.78) and (542.62,102.5) .. (537.22,102.5) .. controls (531.82,102.5) and (527.45,95.78) .. (527.45,87.5) -- cycle ;
\draw    (537.22,72.5) -- (626.3,71.5) ;
\draw [fill={rgb, 255:red, 180; green, 180; blue, 180 }  ,fill opacity=1 ]   (537.22,102.5) -- (626.3,101.5) ;
\draw    (626.3,192.5) .. controls (639.94,192.5) and (638.51,162.5) .. (626.3,162.5) ;
\draw [fill={rgb, 255:red, 180; green, 180; blue, 180 }  ,fill opacity=1 ] [dash pattern={on 4.5pt off 4.5pt}]  (626.3,162.5) .. controls (613.37,162.5) and (614.09,191) .. (626.3,192.5) ;
\draw   (527.45,178.5) .. controls (527.45,170.22) and (531.82,163.5) .. (537.22,163.5) .. controls (542.62,163.5) and (547,170.22) .. (547,178.5) .. controls (547,186.78) and (542.62,193.5) .. (537.22,193.5) .. controls (531.82,193.5) and (527.45,186.78) .. (527.45,178.5) -- cycle ;
\draw    (537.22,163.5) -- (626.3,162.5) ;
\draw    (537.22,193.5) -- (626.3,192.5) ;

\draw (65,124.4) node [anchor=north west][inner sep=0.75pt]  [color={rgb, 255:red, 208; green, 2; blue, 27 }  ,opacity=1 ]  {$c$};
\draw (170,128.4) node [anchor=north west][inner sep=0.75pt]    {$\cup $};
\draw (289,129.4) node [anchor=north west][inner sep=0.75pt]    {$\cong $};
\draw (471,124.4) node [anchor=north west][inner sep=0.75pt]    {$\cong $};

\end{tikzpicture}

\caption{The $2$-handle attachment on $\partial M$}
\label{figof2handleattachmentonbM}
\end{figure}
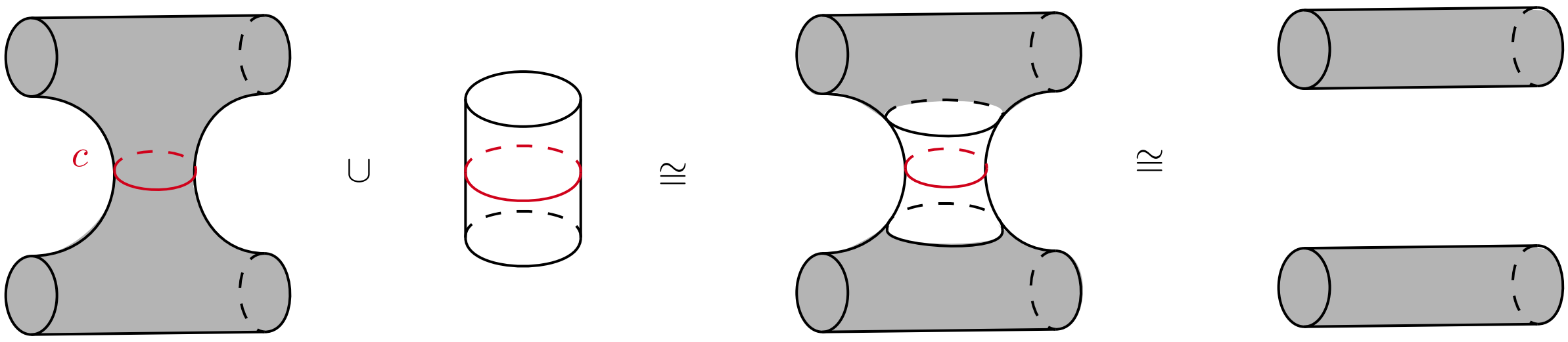

As $r$ varies from $r_1$ to $r_5$ in Figure~\ref{figofbMonalpha}, the circle shown in red first appears in $(\pi_0|_{\partial M_0})^{-1}(\alpha_{r_2})$. If we attach a $2$-handle to $(\pi_0|_{\partial M_0})^{-1}(\alpha_{r_3})$ along the circle $c$ as the attaching circle, then the resulting boundary is diffeomorphic to $(\pi_0|_{\partial M_0})^{-1}(\alpha_{r_5})$ (see Figure~\ref{figof2handleattachmentonbM}). Thus, the attachment of $B$ corresponds to the attachment of a $2$-handle. Although we omit the details, the framing coefficient is seen to be $0$ by observing that a neighborhood of $\{u=0\}$ can be written as the product of $\alpha_{r_3}$ with an open interval.

The situation is essentially the same when $m_i\geq3$. 
In this case, $S\cap B$ consists of disjoint $(m_i-1)$ segments. The above discussion tells us that a $2$-handle attachment appears each time $\alpha_{r}$ crosses the critical value segment. Thus, $(m_i-1)$ $2$-handles are attached in the same manner.

It remains to draw these attaching circles in the Kirby diagram in order to complete the Kirby diagram of $M_0$. Some care is required here. Indeed, since we have been drawing the Kirby diagram of $M_0$ on
\[
\partial\bigl((D-\nu(\Gamma))\times D_y\bigr),
\]
the attaching circles appearing in Figure~\ref{figof2handleattachmentonbM} must be isotoped onto this boundary. We shall explain how this is done in Example~\ref{handledecomof23}.

\begin{ex}
[$f(x,y)=x^2-y^3$]~\label{handledecomof23}
Let
\[
C=f^{-1}(0).
\]
As a surface, $C$ has a unique singular point at $(0,0)$, and for every $x\neq 0$, the fiber $L_x$ intersects $C$ transversely. Hence
\[
X=\{0\},
\]
and we may choose the non-intersecting arc system, $\Gamma$, and $\nu(\Gamma)$ as shown in Figure~\ref{figofgammaof23}.

\begin{figure}
\centering

\tikzset{every picture/.style={line width=0.75pt}} 

\begin{tikzpicture}[x=0.75pt,y=0.75pt,yscale=-1,xscale=1]

\draw   (119,140) .. controls (119,95.54) and (155.04,59.5) .. (199.5,59.5) .. controls (243.96,59.5) and (280,95.54) .. (280,140) .. controls (280,184.46) and (243.96,220.5) .. (199.5,220.5) .. controls (155.04,220.5) and (119,184.46) .. (119,140) -- cycle ;
\draw  [fill={rgb, 255:red, 0; green, 0; blue, 0 }  ,fill opacity=1 ] (197,140) .. controls (197,138.62) and (198.12,137.5) .. (199.5,137.5) .. controls (200.88,137.5) and (202,138.62) .. (202,140) .. controls (202,141.38) and (200.88,142.5) .. (199.5,142.5) .. controls (198.12,142.5) and (197,141.38) .. (197,140) -- cycle ;
\draw  [fill={rgb, 255:red, 0; green, 0; blue, 0 }  ,fill opacity=1 ] (237,140.5) .. controls (237,139.12) and (238.12,138) .. (239.5,138) .. controls (240.88,138) and (242,139.12) .. (242,140.5) .. controls (242,141.88) and (240.88,143) .. (239.5,143) .. controls (238.12,143) and (237,141.88) .. (237,140.5) -- cycle ;
\draw    (199.5,140) -- (280,140) ;
\draw    (244,113) .. controls (253,113) and (260,118) .. (262,141) ;
\draw  [draw opacity=0] (520.41,149.81) .. controls (515.57,189.64) and (481.64,220.5) .. (440.5,220.5) .. controls (396.04,220.5) and (360,184.46) .. (360,140) .. controls (360,95.54) and (396.04,59.5) .. (440.5,59.5) .. controls (481.64,59.5) and (515.57,90.36) .. (520.41,130.19) -- (440.5,140) -- cycle ; \draw   (520.41,149.81) .. controls (515.57,189.64) and (481.64,220.5) .. (440.5,220.5) .. controls (396.04,220.5) and (360,184.46) .. (360,140) .. controls (360,95.54) and (396.04,59.5) .. (440.5,59.5) .. controls (481.64,59.5) and (515.57,90.36) .. (520.41,130.19) ;  
\draw  [draw opacity=0] (457.82,150) .. controls (454.37,155.98) and (447.9,160) .. (440.5,160) .. controls (429.45,160) and (420.5,151.05) .. (420.5,140) .. controls (420.5,128.95) and (429.45,120) .. (440.5,120) .. controls (447.9,120) and (454.37,124.02) .. (457.82,130) -- (440.5,140) -- cycle ; \draw   (457.82,150) .. controls (454.37,155.98) and (447.9,160) .. (440.5,160) .. controls (429.45,160) and (420.5,151.05) .. (420.5,140) .. controls (420.5,128.95) and (429.45,120) .. (440.5,120) .. controls (447.9,120) and (454.37,124.02) .. (457.82,130) ;  
\draw    (457.82,130) -- (521,130) ;
\draw    (457.82,150) -- (521,150) ;
\draw  [fill={rgb, 255:red, 0; green, 0; blue, 0 }  ,fill opacity=1 ] (438,140) .. controls (438,138.62) and (439.12,137.5) .. (440.5,137.5) .. controls (441.88,137.5) and (443,138.62) .. (443,140) .. controls (443,141.38) and (441.88,142.5) .. (440.5,142.5) .. controls (439.12,142.5) and (438,141.38) .. (438,140) -- cycle ;

\draw (227,103.4) node [anchor=north west][inner sep=0.75pt]    {$\Gamma $};
\draw (185,140.4) node [anchor=north west][inner sep=0.75pt]    {$0$};
\draw (425,137.4) node [anchor=north west][inner sep=0.75pt]    {$0$};

\end{tikzpicture}

\caption{$\Gamma$ and $\nu(\Gamma)$ for $f(x,y)=x^2-y^3$}
\label{figofgammaof23}
\end{figure}
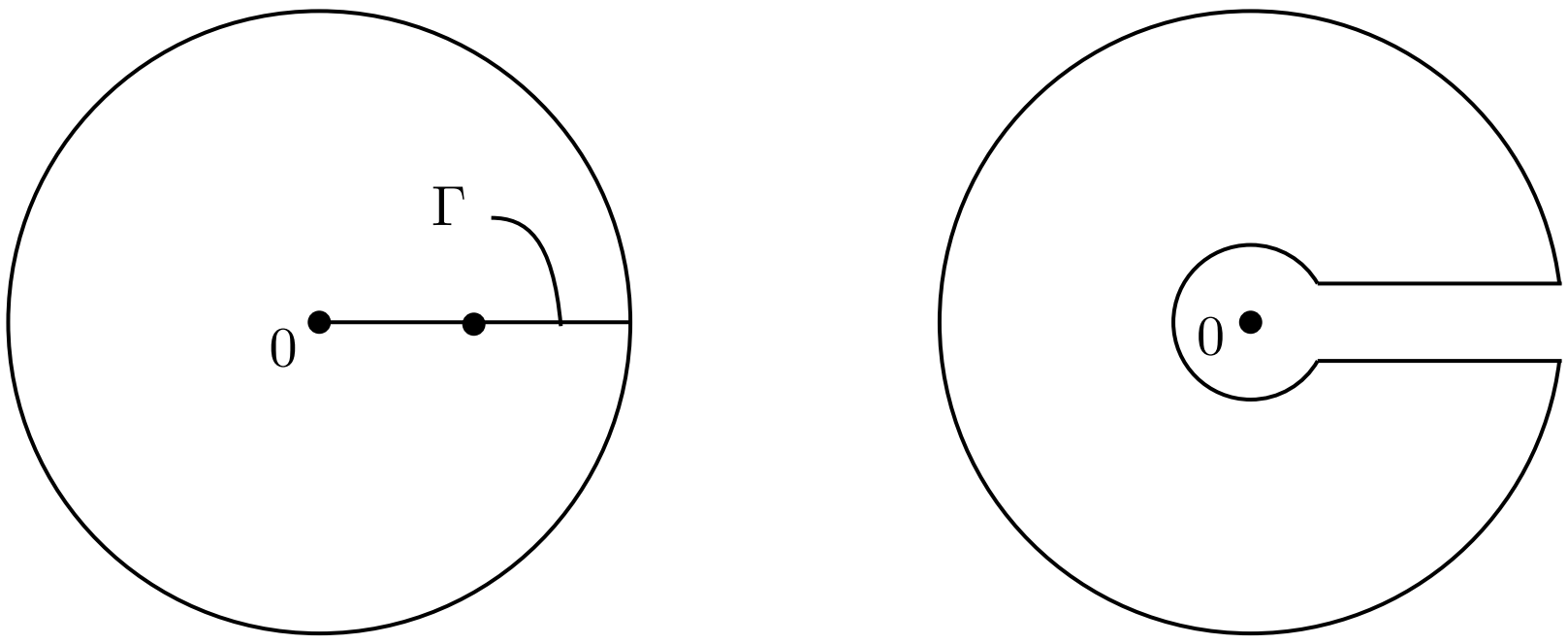

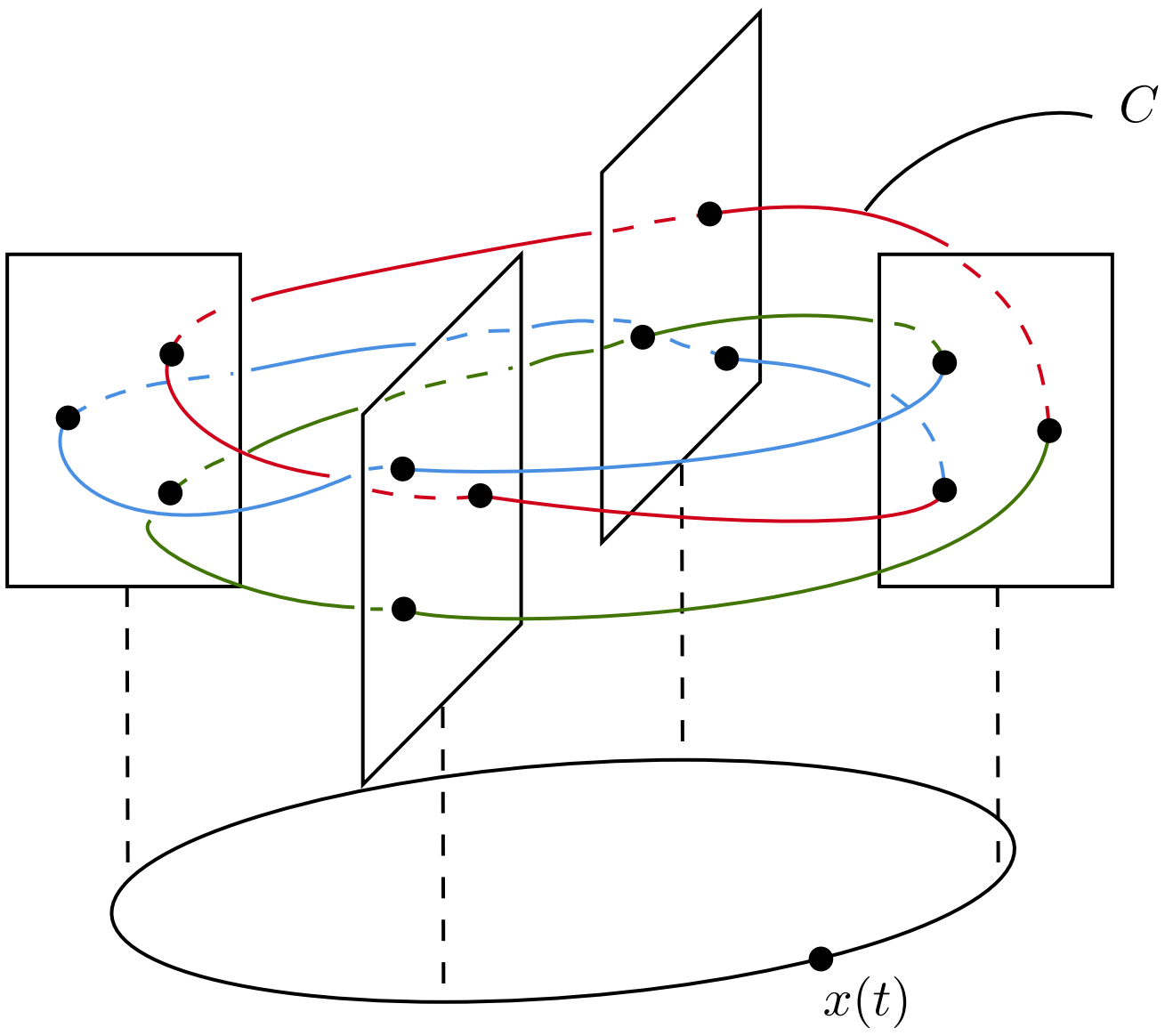
\begin{figure}
\centering

\tikzset{every picture/.style={line width=0.75pt}} 

\begin{tikzpicture}[x=0.75pt,y=0.75pt,yscale=-1,xscale=1]

\draw [color={rgb, 255:red, 74; green, 144; blue, 226 }  ,draw opacity=1 ] [dash pattern={on 4.5pt off 4.5pt}]  (377,100.25) .. controls (385,104.25) and (382.5,100.75) .. (392.91,105.59) ;
\draw   (224.11,252.87) .. controls (242.71,234.03) and (312.73,218.75) .. (380.5,218.75) .. controls (448.26,218.75) and (488.12,234.03) .. (469.51,252.87) .. controls (450.91,271.72) and (380.89,287) .. (313.12,287) .. controls (245.35,287) and (205.5,271.72) .. (224.11,252.87) -- cycle ;
\draw  [color={rgb, 255:red, 0; green, 0; blue, 0 }  ,draw opacity=1 ] (357.75,53.2) -- (402.37,8) -- (402.37,112.24) -- (357.75,157.44) -- cycle ;
\draw   (290.36,121.45) -- (334.99,76.25) -- (334.99,180.49) -- (290.36,225.7) -- cycle ;
\draw   (190.1,76.25) -- (255.79,76.25) -- (255.79,169.87) -- (190.1,169.87) -- cycle ;
\draw   (435.98,76.25) -- (501.67,76.25) -- (501.67,169.87) -- (435.98,169.87) -- cycle ;
\draw  [dash pattern={on 4.5pt off 4.5pt}]  (223.87,169.65) -- (224.11,252.87) ;
\draw  [dash pattern={on 4.5pt off 4.5pt}]  (469.28,169.65) -- (469.51,252.87) ;
\draw  [dash pattern={on 4.5pt off 4.5pt}]  (312.88,203.78) -- (313.12,287) ;
\draw  [dash pattern={on 4.5pt off 4.5pt}]  (380.26,135.53) -- (380.5,218.75) ;
\draw [color={rgb, 255:red, 208; green, 2; blue, 27 }  ,draw opacity=1 ] [dash pattern={on 4.5pt off 4.5pt}]  (459.67,79) .. controls (470.02,86.25) and (475.82,94.3) .. (479.18,102.6) .. controls (482.31,110.33) and (483.32,118.26) .. (483.93,125.95) ;
\draw [color={rgb, 255:red, 65; green, 117; blue, 5 }  ,draw opacity=1 ] [dash pattern={on 4.5pt off 4.5pt}]  (440.2,95.8) .. controls (445.4,96.2) and (452.6,99.4) .. (454.38,106.79) ;
\draw [color={rgb, 255:red, 74; green, 144; blue, 226 }  ,draw opacity=1 ] [dash pattern={on 4.5pt off 4.5pt}]  (439.4,115.8) .. controls (448.4,121.8) and (453.67,129) .. (454.38,142.71) ;
\draw [color={rgb, 255:red, 208; green, 2; blue, 27 }  ,draw opacity=1 ]   (388.18,64.88) .. controls (415,61) and (435,62.2) .. (455.4,73.8) ;
\draw [color={rgb, 255:red, 65; green, 117; blue, 5 }  ,draw opacity=1 ]   (369.27,99.6) .. controls (393.8,93) and (417.8,92.2) .. (434.2,95) ;
\draw [color={rgb, 255:red, 74; green, 144; blue, 226 }  ,draw opacity=1 ]   (392.91,105.59) .. controls (410.5,107.25) and (418.5,107.75) .. (433.4,113.4) ;
\draw  [fill={rgb, 255:red, 0; green, 0; blue, 0 }  ,fill opacity=1 ] (366.31,99.6) .. controls (366.31,97.95) and (367.64,96.61) .. (369.27,96.61) .. controls (370.9,96.61) and (372.22,97.95) .. (372.22,99.6) .. controls (372.22,101.26) and (370.9,102.6) .. (369.27,102.6) .. controls (367.64,102.6) and (366.31,101.26) .. (366.31,99.6) -- cycle ;
\draw  [fill={rgb, 255:red, 0; green, 0; blue, 0 }  ,fill opacity=1 ] (389.96,105.59) .. controls (389.96,103.94) and (391.28,102.6) .. (392.91,102.6) .. controls (394.54,102.6) and (395.87,103.94) .. (395.87,105.59) .. controls (395.87,107.24) and (394.54,108.58) .. (392.91,108.58) .. controls (391.28,108.58) and (389.96,107.24) .. (389.96,105.59) -- cycle ;
\draw [color={rgb, 255:red, 208; green, 2; blue, 27 }  ,draw opacity=1 ] [dash pattern={on 4.5pt off 4.5pt}]  (360.83,69.67) .. controls (367.17,68.67) and (371.13,67.4) .. (373.17,67) .. controls (375.2,66.6) and (380.17,66) .. (388.18,64.88) ;
\draw [color={rgb, 255:red, 65; green, 117; blue, 5 }  ,draw opacity=1 ] [dash pattern={on 4.5pt off 4.5pt}]  (358.2,102.6) .. controls (363,101.4) and (365.8,99.4) .. (369.27,99.6) ;
\draw [color={rgb, 255:red, 65; green, 117; blue, 5 }  ,draw opacity=1 ] [dash pattern={on 4.5pt off 4.5pt}]  (236.08,143.51) .. controls (240.2,139.4) and (247.4,135) .. (255,132.6) ;
\draw [color={rgb, 255:red, 65; green, 117; blue, 5 }  ,draw opacity=1 ]   (258,132) .. controls (267.4,126.6) and (281.8,121.8) .. (289,119.8) ;
\draw [color={rgb, 255:red, 65; green, 117; blue, 5 }  ,draw opacity=1 ] [dash pattern={on 4.5pt off 4.5pt}]  (296.6,117.4) .. controls (306.2,112.6) and (325.4,110.2) .. (332.6,108.2) ;
\draw [color={rgb, 255:red, 65; green, 117; blue, 5 }  ,draw opacity=1 ]   (337.4,107.4) .. controls (346.6,103.8) and (348.2,104.6) .. (355.4,103.4) ;
\draw [color={rgb, 255:red, 208; green, 2; blue, 27 }  ,draw opacity=1 ] [dash pattern={on 4.5pt off 4.5pt}]  (236.48,104.39) .. controls (236.83,96.67) and (251.43,91.2) .. (253.83,90) ;
\draw [color={rgb, 255:red, 208; green, 2; blue, 27 }  ,draw opacity=1 ]   (258.95,89.26) .. controls (267.07,85.47) and (349.83,70.33) .. (354.83,70.33) ;
\draw [color={rgb, 255:red, 74; green, 144; blue, 226 }  ,draw opacity=1 ] [dash pattern={on 4.5pt off 4.5pt}]  (207.24,122.35) .. controls (220.43,113) and (237.57,111.86) .. (253.86,109.86) ;
\draw [color={rgb, 255:red, 74; green, 144; blue, 226 }  ,draw opacity=1 ]   (258.86,108.83) .. controls (272.62,106.14) and (289,102.43) .. (305.29,101.57) ;
\draw [color={rgb, 255:red, 74; green, 144; blue, 226 }  ,draw opacity=1 ] [dash pattern={on 4.5pt off 4.5pt}]  (314,100.25) .. controls (320.71,98.71) and (321.5,97.75) .. (332,97.75) ;
\draw [color={rgb, 255:red, 74; green, 144; blue, 226 }  ,draw opacity=1 ]   (338,96.75) .. controls (341.5,95.75) and (352.07,94.39) .. (355.5,95.25) ;
\draw [color={rgb, 255:red, 208; green, 2; blue, 27 }  ,draw opacity=1 ]   (236.48,104.39) .. controls (231,111.75) and (241,133.25) .. (281,138.75) ;
\draw [color={rgb, 255:red, 74; green, 144; blue, 226 }  ,draw opacity=1 ]   (207.24,122.35) .. controls (196.5,136.25) and (224,165.75) .. (287,138.75) ;
\draw [color={rgb, 255:red, 74; green, 144; blue, 226 }  ,draw opacity=1 ]   (292,136.75) -- (296,136.25) ;
\draw [color={rgb, 255:red, 208; green, 2; blue, 27 }  ,draw opacity=1 ] [dash pattern={on 4.5pt off 4.5pt}]  (293,142.75) .. controls (301.5,144.75) and (315.5,145.75) .. (323.47,144.27) ;
\draw [color={rgb, 255:red, 208; green, 2; blue, 27 }  ,draw opacity=1 ]   (323.47,144.27) .. controls (365,150.75) and (450.5,157.25) .. (454.38,142.71) ;
\draw [color={rgb, 255:red, 65; green, 117; blue, 5 }  ,draw opacity=1 ]   (230.5,151.25) .. controls (224,157.25) and (255.09,174.24) .. (288,175.75) ;
\draw [color={rgb, 255:red, 65; green, 117; blue, 5 }  ,draw opacity=1 ]   (292.5,176.25) -- (296,176.25) ;
\draw [color={rgb, 255:red, 65; green, 117; blue, 5 }  ,draw opacity=1 ]   (301.91,176.26) .. controls (310,182.25) and (478,183.25) .. (483.93,125.95) ;
\draw [color={rgb, 255:red, 74; green, 144; blue, 226 }  ,draw opacity=1 ]   (301.58,136.75) .. controls (336.5,139.75) and (453,134.75) .. (454.38,106.79) ;
\draw [color={rgb, 255:red, 74; green, 144; blue, 226 }  ,draw opacity=1 ]   (361,94.75) -- (366,95.25) ;
\draw  [fill={rgb, 255:red, 0; green, 0; blue, 0 }  ,fill opacity=1 ] (233.53,104.39) .. controls (233.53,102.74) and (234.85,101.4) .. (236.48,101.4) .. controls (238.12,101.4) and (239.44,102.74) .. (239.44,104.39) .. controls (239.44,106.04) and (238.12,107.38) .. (236.48,107.38) .. controls (234.85,107.38) and (233.53,106.04) .. (233.53,104.39) -- cycle ;
\draw  [fill={rgb, 255:red, 0; green, 0; blue, 0 }  ,fill opacity=1 ] (233.13,143.51) .. controls (233.13,141.86) and (234.45,140.52) .. (236.08,140.52) .. controls (237.72,140.52) and (239.04,141.86) .. (239.04,143.51) .. controls (239.04,145.17) and (237.72,146.51) .. (236.08,146.51) .. controls (234.45,146.51) and (233.13,145.17) .. (233.13,143.51) -- cycle ;
\draw  [fill={rgb, 255:red, 0; green, 0; blue, 0 }  ,fill opacity=1 ] (204.28,122.35) .. controls (204.28,120.7) and (205.6,119.36) .. (207.24,119.36) .. controls (208.87,119.36) and (210.19,120.7) .. (210.19,122.35) .. controls (210.19,124) and (208.87,125.34) .. (207.24,125.34) .. controls (205.6,125.34) and (204.28,124) .. (204.28,122.35) -- cycle ;
\draw  [fill={rgb, 255:red, 0; green, 0; blue, 0 }  ,fill opacity=1 ] (480.98,125.95) .. controls (480.98,124.29) and (482.3,122.95) .. (483.93,122.95) .. controls (485.57,122.95) and (486.89,124.29) .. (486.89,125.95) .. controls (486.89,127.6) and (485.57,128.94) .. (483.93,128.94) .. controls (482.3,128.94) and (480.98,127.6) .. (480.98,125.95) -- cycle ;
\draw  [fill={rgb, 255:red, 0; green, 0; blue, 0 }  ,fill opacity=1 ] (451.43,106.79) .. controls (451.43,105.13) and (452.75,103.79) .. (454.38,103.79) .. controls (456.01,103.79) and (457.34,105.13) .. (457.34,106.79) .. controls (457.34,108.44) and (456.01,109.78) .. (454.38,109.78) .. controls (452.75,109.78) and (451.43,108.44) .. (451.43,106.79) -- cycle ;
\draw  [fill={rgb, 255:red, 0; green, 0; blue, 0 }  ,fill opacity=1 ] (451.43,142.71) .. controls (451.43,141.06) and (452.75,139.72) .. (454.38,139.72) .. controls (456.01,139.72) and (457.34,141.06) .. (457.34,142.71) .. controls (457.34,144.36) and (456.01,145.7) .. (454.38,145.7) .. controls (452.75,145.7) and (451.43,144.36) .. (451.43,142.71) -- cycle ;
\draw  [fill={rgb, 255:red, 0; green, 0; blue, 0 }  ,fill opacity=1 ] (298.63,136.75) .. controls (298.63,135.09) and (299.95,133.75) .. (301.58,133.75) .. controls (303.22,133.75) and (304.54,135.09) .. (304.54,136.75) .. controls (304.54,138.4) and (303.22,139.74) .. (301.58,139.74) .. controls (299.95,139.74) and (298.63,138.4) .. (298.63,136.75) -- cycle ;
\draw  [fill={rgb, 255:red, 0; green, 0; blue, 0 }  ,fill opacity=1 ] (320.52,144.27) .. controls (320.52,142.62) and (321.84,141.28) .. (323.47,141.28) .. controls (325.1,141.28) and (326.43,142.62) .. (326.43,144.27) .. controls (326.43,145.92) and (325.1,147.27) .. (323.47,147.27) .. controls (321.84,147.27) and (320.52,145.92) .. (320.52,144.27) -- cycle ;
\draw  [fill={rgb, 255:red, 0; green, 0; blue, 0 }  ,fill opacity=1 ] (298.96,176.26) .. controls (298.96,174.61) and (300.28,173.27) .. (301.91,173.27) .. controls (303.55,173.27) and (304.87,174.61) .. (304.87,176.26) .. controls (304.87,177.91) and (303.55,179.25) .. (301.91,179.25) .. controls (300.28,179.25) and (298.96,177.91) .. (298.96,176.26) -- cycle ;
\draw  [fill={rgb, 255:red, 0; green, 0; blue, 0 }  ,fill opacity=1 ] (385.23,64.88) .. controls (385.23,63.22) and (386.55,61.88) .. (388.18,61.88) .. controls (389.82,61.88) and (391.14,63.22) .. (391.14,64.88) .. controls (391.14,66.53) and (389.82,67.87) .. (388.18,67.87) .. controls (386.55,67.87) and (385.23,66.53) .. (385.23,64.88) -- cycle ;
\draw    (432,64) .. controls (446,44.5) and (479,32.5) .. (496,37.5) ;
\draw  [fill={rgb, 255:red, 0; green, 0; blue, 0 }  ,fill opacity=1 ] (416.56,274.87) .. controls (416.56,273.22) and (417.88,271.88) .. (419.51,271.88) .. controls (421.15,271.88) and (422.47,273.22) .. (422.47,274.87) .. controls (422.47,276.53) and (421.15,277.87) .. (419.51,277.87) .. controls (417.88,277.87) and (416.56,276.53) .. (416.56,274.87) -- cycle ;

\draw (502,27.4) node [anchor=north west][inner sep=0.75pt]    {$C$};
\draw (418.56,278.27) node [anchor=north west][inner sep=0.75pt]    {$x( t)$};

\end{tikzpicture}

\caption{The behavior of $C$ near the singular point}
\label{figofmonodoromyof23}
\end{figure}

Setting
\[
x(t)=e^{2\pi i t},
\]
the coordinate $y$ takes the three values
\[
L_{x(t)}\cap C
=
\left\{
e^{\frac{2}{3}\pi i(k+2t)}
\mid
k=0,1,2
\right\}
\]
on each fiber $L_{x(t)}$. 
As $t$ varies from $0$ to $1$, that is, as $x$ moves once counterclockwise around the singular point, the monodromy shown in Figure~\ref{figofmonodoromyof23} is obtained.
Combining the above observations with the fact that the inverse monodromy appears when we traverse the arc corresponding to $\partial D$, the dotted circles representing the $1$-handles can be drawn as shown in Figure~\ref{figof1handleof23}. At this stage, the diagram is an unlink.
It remains to isotope the attaching circles of the $3-1=2$ $2$-handles as shown in Figure~\ref{figofmovingattachingcircle}. We finally obtain the Kirby diagram shown in Figure~\ref{figofkirby23}.

\begin{figure}
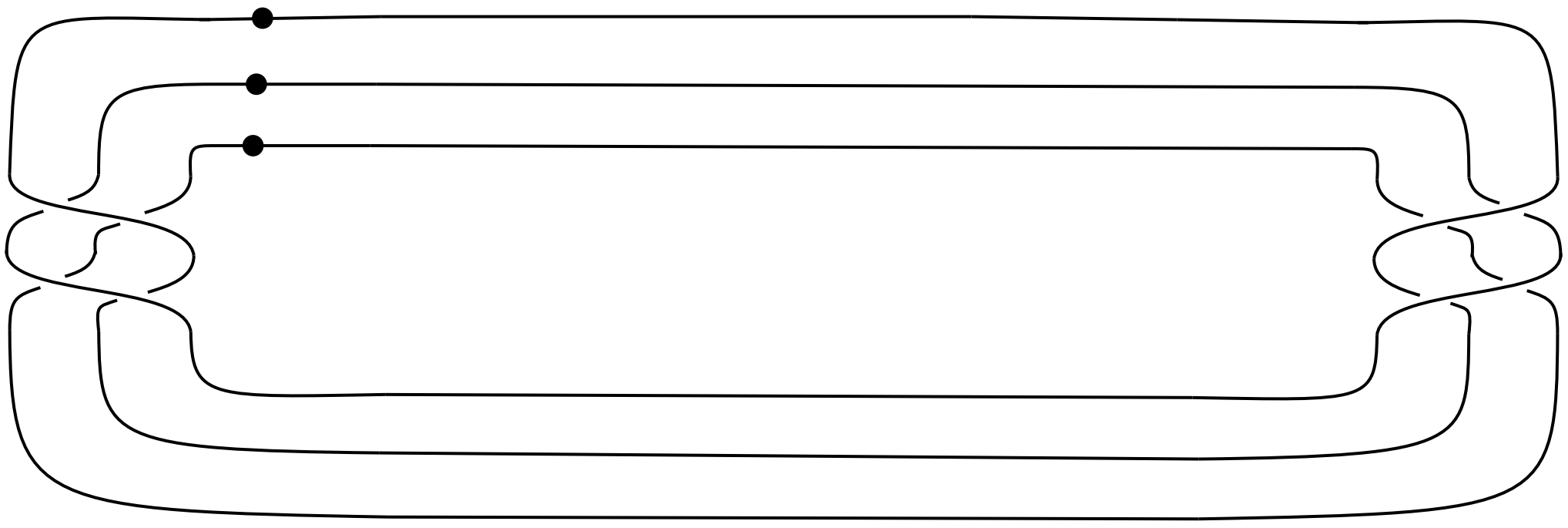

\centering

\tikzset{every picture/.style={line width=0.75pt}} 



\caption{The dotted circles representing the $1$-handles of $\C^2-C$ obtained from $\Gamma$}
\label{figof1handleof23}
\end{figure}

\begin{figure}
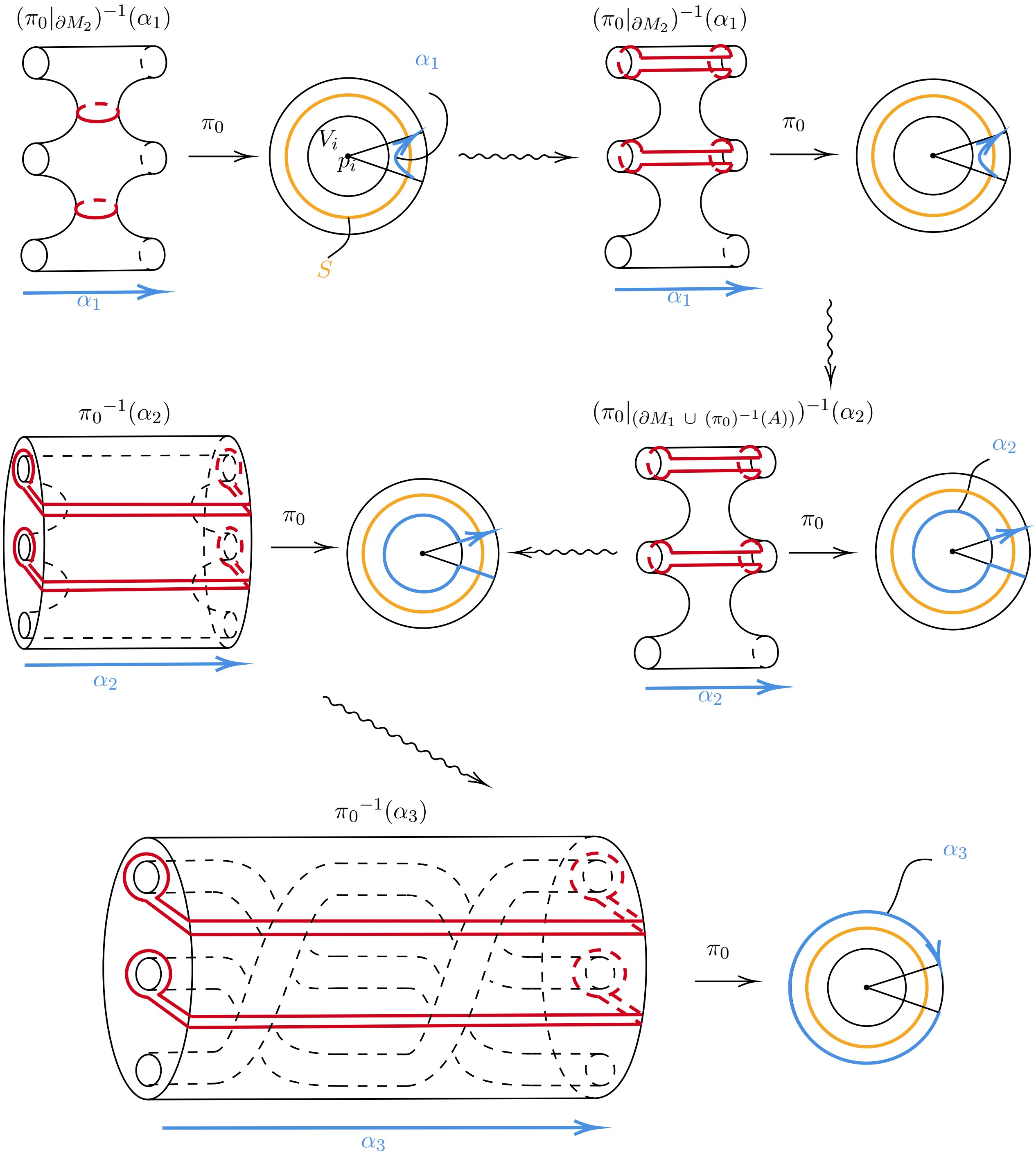

\centering

\tikzset{every picture/.style={line width=0.75pt}} 

%

\caption{Isotopy of the attaching circle of the $2$-handle}
\label{figofmovingattachingcircle}
\end{figure}

\begin{figure}
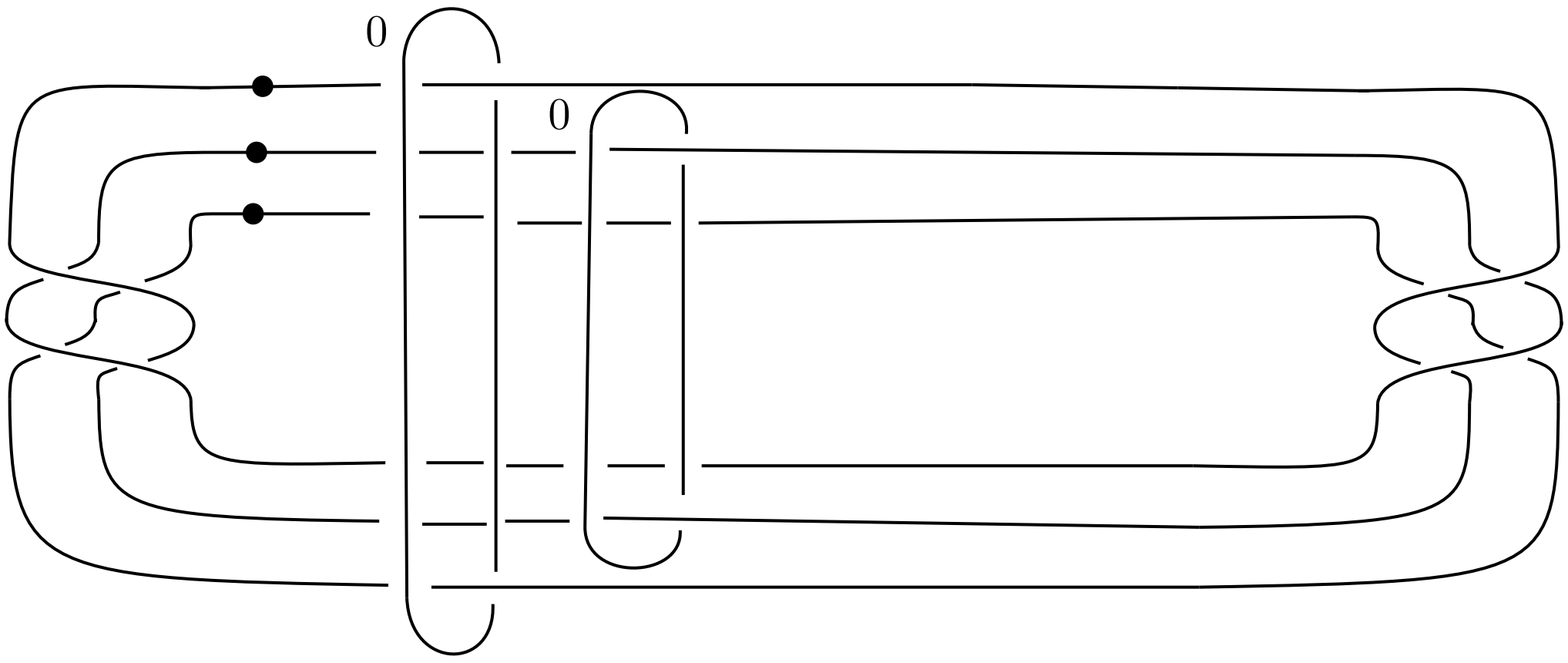

\centering

\tikzset{every picture/.style={line width=0.75pt}} 

%

\caption{A Kirby diagram of $\C^2-C$ obtained from $\Gamma$}
\label{figofkirby23}
\end{figure}

\end{ex}

\section{Handle decompositions and Kirby diagrams of Kaliman modifications in complex dimension two}\label{mainresult1}

\subsection{Proof of Theorem~\ref{main1}}

By Theorem~\ref{kaliman2handle}, we know that $\kalmod(\C^2,C,a)$ is diffeomorphic to the manifold obtained from the complement $\C^2-C$ by attaching a $2$-handle, and that this $2$-handle corresponds to the $2$-handle in the handle decomposition of $\overline{\C P^2}$ described in Example~\ref{CPnhandles}. Therefore, to prove the theorem, it remains to determine where the attaching circle of this $2$-handle should be drawn in the Kirby diagram obtained by the method described in Section~\ref{comphandledecom}.

We first recall the algorithm for constructing the Kirby diagram from Section~\ref{comphandledecom}. All notations are the same as in the previous section.

\begin{description}

\item[Algorithm]~\\
\begin{itemize}
\item[(Section~\ref{prepforcomphandledecom})]
We defined the set $X$ and the manifold $M_0$, whose interior is diffeomorphic to $\C^2-C$. We then considered a handle decomposition of $M_0$.

\item[(Section~\ref{sugawara1handle})]
Starting from the non-intersecting arc system
\[
s_0,s_1,\dots,s_N,
\]
we constructed the graph $\Gamma$ and its neighborhood $\nu(\Gamma)$, and considered the total space $M_1$ of a trivial bundle. Its fiber is obtained from $D_y$ by removing $n$ sufficiently small disks. We saw that $M_1$ is obtained from $D^4$ by attaching $n$ $1$-handles (Proposition~\ref{sugawara1handleprop}). The dotted circles representing the $1$-handles are drawn along $\partial(D-\nu(\Gamma))$ so as to reflect the monodromy.

\item[(Section~\ref{sugawara2handle})]
We saw that attaching the previously removed submanifold 
$\pi_0^{-1}(\nu(\Gamma))$ 
corresponds to attaching $2$-handles. As a point $p$ on the line segment joining $p_i$ to $p_i'$ moves away from $p_i$, the number of connected components of
\[
\nu(C)\cap \pi^{-1}(p)
\]
increases. This change is realized by attaching a $2$-handle with framing $0$ along the circle that appears in this process (Figure~\ref{figofbMonalpha}). By moving the attaching circle as in Figure~\ref{figofmovingattachingcircle}, we draw it in the Kirby diagram.
\end{itemize}
\end{description}

\begin{figure}
\centering

\tikzset{every picture/.style={line width=0.75pt}} 

\begin{tikzpicture}[x=0.75pt,y=0.75pt,yscale=-1,xscale=1]

\draw  [fill={rgb, 255:red, 0; green, 0; blue, 0 }  ,fill opacity=1 ] (277.17,143) .. controls (277.17,141.62) and (278.29,140.5) .. (279.67,140.5) .. controls (281.05,140.5) and (282.17,141.62) .. (282.17,143) .. controls (282.17,144.38) and (281.05,145.5) .. (279.67,145.5) .. controls (278.29,145.5) and (277.17,144.38) .. (277.17,143) -- cycle ;
\draw  [fill={rgb, 255:red, 0; green, 0; blue, 0 }  ,fill opacity=1 ] (413.51,166.95) .. controls (413.51,165.57) and (414.63,164.45) .. (416.01,164.45) .. controls (417.39,164.45) and (418.51,165.57) .. (418.51,166.95) .. controls (418.51,168.33) and (417.39,169.45) .. (416.01,169.45) .. controls (414.63,169.45) and (413.51,168.33) .. (413.51,166.95) -- cycle ;
\draw    (279.67,143) -- (340,228.5) ;
\draw    (338.46,119.83) -- (340,226) ;
\draw    (416.01,166.95) -- (340,228.5) ;
\draw  [fill={rgb, 255:red, 0; green, 0; blue, 0 }  ,fill opacity=1 ] (337.5,228.5) .. controls (337.5,227.12) and (338.62,226) .. (340,226) .. controls (341.38,226) and (342.5,227.12) .. (342.5,228.5) .. controls (342.5,229.88) and (341.38,231) .. (340,231) .. controls (338.62,231) and (337.5,229.88) .. (337.5,228.5) -- cycle ;
\draw    (340,231) -- (340,264) ;
\draw  [fill={rgb, 255:red, 0; green, 0; blue, 0 }  ,fill opacity=1 ] (337.5,261.5) .. controls (337.5,260.12) and (338.62,259) .. (340,259) .. controls (341.38,259) and (342.5,260.12) .. (342.5,261.5) .. controls (342.5,262.88) and (341.38,264) .. (340,264) .. controls (338.62,264) and (337.5,262.88) .. (337.5,261.5) -- cycle ;
\draw  [draw opacity=0] (326.16,261.2) .. controls (269.82,251.33) and (227,202.17) .. (227,143) .. controls (227,76.73) and (280.73,23) .. (347,23) .. controls (413.27,23) and (467,76.73) .. (467,143) .. controls (467,206.46) and (417.74,258.41) .. (355.37,262.71) -- (347,143) -- cycle ; \draw   (326.16,261.2) .. controls (269.82,251.33) and (227,202.17) .. (227,143) .. controls (227,76.73) and (280.73,23) .. (347,23) .. controls (413.27,23) and (467,76.73) .. (467,143) .. controls (467,206.46) and (417.74,258.41) .. (355.37,262.71) ;  
\draw    (326.5,216) -- (326.16,261.2) ;
\draw    (356.25,221) -- (355.37,262.71) ;
\draw    (274.57,146.13) -- (326.5,216) ;
\draw    (284,140) -- (334.5,205.5) ;
\draw    (333.5,117.5) -- (334.5,205.5) ;
\draw    (343.5,117.5) -- (344.75,218) ;
\draw  [fill={rgb, 255:red, 0; green, 0; blue, 0 }  ,fill opacity=1 ] (373.87,108.17) .. controls (373.87,107.56) and (374.36,107.07) .. (374.97,107.07) .. controls (375.57,107.07) and (376.07,107.56) .. (376.07,108.17) .. controls (376.07,108.77) and (375.57,109.27) .. (374.97,109.27) .. controls (374.36,109.27) and (373.87,108.77) .. (373.87,108.17) -- cycle ;
\draw  [fill={rgb, 255:red, 0; green, 0; blue, 0 }  ,fill opacity=1 ] (401.87,123.77) .. controls (401.87,123.16) and (402.36,122.67) .. (402.97,122.67) .. controls (403.57,122.67) and (404.07,123.16) .. (404.07,123.77) .. controls (404.07,124.37) and (403.57,124.87) .. (402.97,124.87) .. controls (402.36,124.87) and (401.87,124.37) .. (401.87,123.77) -- cycle ;
\draw  [fill={rgb, 255:red, 0; green, 0; blue, 0 }  ,fill opacity=1 ] (389.87,112.97) .. controls (389.87,112.36) and (390.36,111.87) .. (390.97,111.87) .. controls (391.57,111.87) and (392.07,112.36) .. (392.07,112.97) .. controls (392.07,113.57) and (391.57,114.07) .. (390.97,114.07) .. controls (390.36,114.07) and (389.87,113.57) .. (389.87,112.97) -- cycle ;
\draw    (419.32,169.86) -- (356.25,221) ;
\draw    (412.67,164.28) -- (344.75,218) ;
\draw  [draw opacity=0] (274.57,146.13) .. controls (271.9,147.1) and (269.02,147.63) .. (266.02,147.63) .. controls (252.21,147.63) and (241.02,136.44) .. (241.02,122.63) .. controls (241.02,108.83) and (252.21,97.63) .. (266.02,97.63) .. controls (279.82,97.63) and (291.02,108.83) .. (291.02,122.63) .. controls (291.02,129.38) and (288.34,135.5) .. (284,140) -- (266.02,122.63) -- cycle ; \draw   (274.57,146.13) .. controls (271.9,147.1) and (269.02,147.63) .. (266.02,147.63) .. controls (252.21,147.63) and (241.02,136.44) .. (241.02,122.63) .. controls (241.02,108.83) and (252.21,97.63) .. (266.02,97.63) .. controls (279.82,97.63) and (291.02,108.83) .. (291.02,122.63) .. controls (291.02,129.38) and (288.34,135.5) .. (284,140) ;  
\draw  [draw opacity=0] (333.96,117.33) .. controls (322.65,114.94) and (314.16,104.9) .. (314.16,92.88) .. controls (314.16,79.07) and (325.35,67.88) .. (339.16,67.88) .. controls (352.97,67.88) and (364.16,79.07) .. (364.16,92.88) .. controls (364.16,105.2) and (355.24,115.44) .. (343.5,117.5) -- (339.16,92.88) -- cycle ; \draw   (333.96,117.33) .. controls (322.65,114.94) and (314.16,104.9) .. (314.16,92.88) .. controls (314.16,79.07) and (325.35,67.88) .. (339.16,67.88) .. controls (352.97,67.88) and (364.16,79.07) .. (364.16,92.88) .. controls (364.16,105.2) and (355.24,115.44) .. (343.5,117.5) ;  
\draw  [draw opacity=0] (412.67,164.28) .. controls (409.02,159.93) and (406.82,154.33) .. (406.82,148.21) .. controls (406.82,134.4) and (418.02,123.21) .. (431.82,123.21) .. controls (445.63,123.21) and (456.82,134.4) .. (456.82,148.21) .. controls (456.82,162.02) and (445.63,173.21) .. (431.82,173.21) .. controls (427.27,173.21) and (423,171.99) .. (419.32,169.86) -- (431.82,148.21) -- cycle ; \draw   (412.67,164.28) .. controls (409.02,159.93) and (406.82,154.33) .. (406.82,148.21) .. controls (406.82,134.4) and (418.02,123.21) .. (431.82,123.21) .. controls (445.63,123.21) and (456.82,134.4) .. (456.82,148.21) .. controls (456.82,162.02) and (445.63,173.21) .. (431.82,173.21) .. controls (427.27,173.21) and (423,171.99) .. (419.32,169.86) ;  
\draw  [color={rgb, 255:red, 208; green, 2; blue, 27 }  ,draw opacity=1 ][fill={rgb, 255:red, 208; green, 2; blue, 27 }  ,fill opacity=1 ] (353.31,244.36) .. controls (353.31,242.98) and (354.43,241.86) .. (355.81,241.86) .. controls (357.19,241.86) and (358.31,242.98) .. (358.31,244.36) .. controls (358.31,245.74) and (357.19,246.86) .. (355.81,246.86) .. controls (354.43,246.86) and (353.31,245.74) .. (353.31,244.36) -- cycle ;
\draw  [fill={rgb, 255:red, 0; green, 0; blue, 0 }  ,fill opacity=1 ] (335.96,119.83) .. controls (335.96,118.45) and (337.08,117.33) .. (338.46,117.33) .. controls (339.84,117.33) and (340.96,118.45) .. (340.96,119.83) .. controls (340.96,121.22) and (339.84,122.33) .. (338.46,122.33) .. controls (337.08,122.33) and (335.96,121.22) .. (335.96,119.83) -- cycle ;
\draw  [fill={rgb, 255:red, 0; green, 0; blue, 0 }  ,fill opacity=1 ] (336.66,92.88) .. controls (336.66,91.49) and (337.78,90.38) .. (339.16,90.38) .. controls (340.54,90.38) and (341.66,91.49) .. (341.66,92.88) .. controls (341.66,94.26) and (340.54,95.38) .. (339.16,95.38) .. controls (337.78,95.38) and (336.66,94.26) .. (336.66,92.88) -- cycle ;
\draw  [fill={rgb, 255:red, 0; green, 0; blue, 0 }  ,fill opacity=1 ] (263.52,122.63) .. controls (263.52,121.25) and (264.64,120.13) .. (266.02,120.13) .. controls (267.4,120.13) and (268.52,121.25) .. (268.52,122.63) .. controls (268.52,124.01) and (267.4,125.13) .. (266.02,125.13) .. controls (264.64,125.13) and (263.52,124.01) .. (263.52,122.63) -- cycle ;
\draw  [fill={rgb, 255:red, 0; green, 0; blue, 0 }  ,fill opacity=1 ] (429.32,148.21) .. controls (429.32,146.83) and (430.44,145.71) .. (431.82,145.71) .. controls (433.21,145.71) and (434.32,146.83) .. (434.32,148.21) .. controls (434.32,149.59) and (433.21,150.71) .. (431.82,150.71) .. controls (430.44,150.71) and (429.32,149.59) .. (429.32,148.21) -- cycle ;
\draw    (384,198.33) -- (454,233) ;

\draw (326,230.4) node [anchor=north west][inner sep=0.75pt]    {$s_{0}$};
\draw (361.87,233.93) node [anchor=north west][inner sep=0.75pt]    {$\textcolor[rgb]{0.82,0.01,0.11}{\pi(a)}$};
\draw (251,101.73) node [anchor=north west][inner sep=0.75pt]    {$p_{1}$};
\draw (329.33,69.73) node [anchor=north west][inner sep=0.75pt]    {$p_{2}$};
\draw (420.67,125.4) node [anchor=north west][inner sep=0.75pt]    {$p_{N}$};
\draw (341,230) node [anchor=north west][inner sep=0.75pt]    {$p_{0}$};
\draw (459,229.07) node [anchor=north west][inner sep=0.75pt]    {$\nu ( \Gamma )$};

\end{tikzpicture}
\caption{$\pi(a)$ and $\nu(\Gamma)$}
\label{figofaandGamma}
\end{figure}
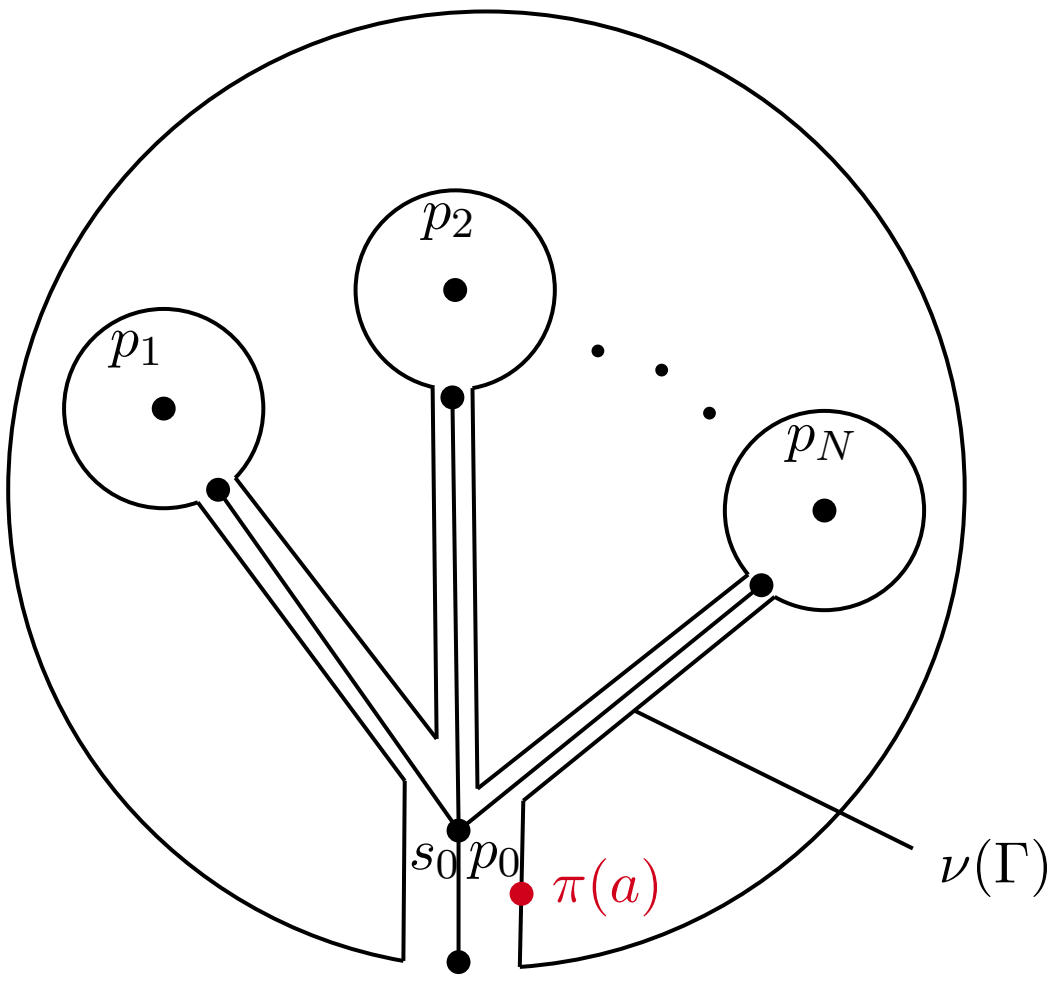

We now wish to add to this Kirby diagram the attaching circle of the $2$-handle attached to $\C^2-C$ in the Kaliman modification $\kalmod(\C^2,C,a)$. We may assume that $\pi(a)\notin X$ by choosing the projection generically. 
Choose the disk $D$ in the base so that it contains $\pi(a)$, and choose $p_0$ and $s_0$ so that $s_0$ passes sufficiently close to $\pi(a)$ and $\pi(a)\in \partial\nu(\Gamma)$ (see Figure~\ref{figofaandGamma}).

The fiber $\pi_0^{-1}(\pi(a))$ is obtained from $D_y$ by removing $n$ small disks. 
Let $D_a$ denote the component of $\nu(C)\cap L_{\pi(a)}$ containing $a$. 
Then $\partial D_a$ corresponds to the attaching circle of the $2$-handle in the Kaliman modification.

Taking these observations into account, a Kirby diagram of $\kalmod(\C^2,C,a)$ can be obtained from the Kirby diagram constructed by the procedure in Section~\ref{comphandledecom} by the following two steps:
\begin{enumerate}
\item Determine which dotted circle representing a $1$-handle corresponds to the component containing $a$.
\item Draw the attaching circle of a $2$-handle with framing $-1$ so that it goes once around that dotted circle.
\end{enumerate}
This completes the proof of Theorem~\ref{main1}. \qed

\subsection{Kirby diagrams of tom Dieck--Petrie surfaces}\label{tdpscontractible}

By Hurewicz's theorem and Whitehead's theorem, it suffices to show that $A_{p,q}$ is simply connected and has trivial integral homology. 

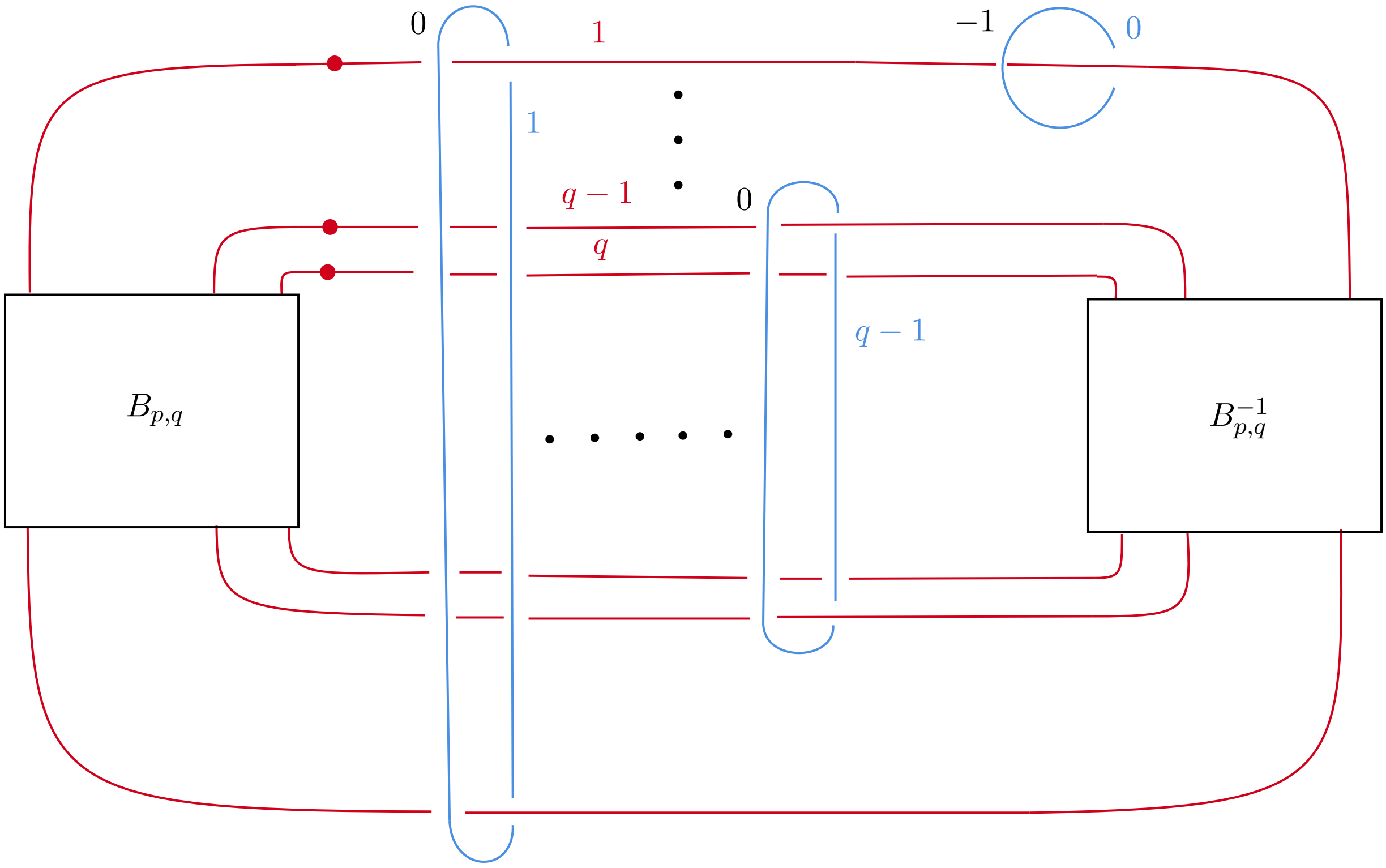
\begin{figure}
\centering

\tikzset{every picture/.style={line width=0.75pt}} 

\begin{tikzpicture}[x=0.75pt,y=0.75pt,yscale=-1,xscale=1]

\draw [color={rgb, 255:red, 208; green, 2; blue, 27 }  ,draw opacity=1 ]   (160.5,48) -- (219.5,47) ;
\draw  [color={rgb, 255:red, 208; green, 2; blue, 27 }  ,draw opacity=1 ][fill={rgb, 255:red, 208; green, 2; blue, 27 }  ,fill opacity=1 ] (178.09,47.5) .. controls (178.09,45.85) and (179.41,44.51) .. (181.04,44.51) .. controls (182.68,44.51) and (184,45.85) .. (184,47.5) .. controls (184,49.15) and (182.68,50.49) .. (181.04,50.49) .. controls (179.41,50.49) and (178.09,49.15) .. (178.09,47.5) -- cycle ;
\draw [color={rgb, 255:red, 74; green, 144; blue, 226 }  ,draw opacity=1 ]   (227,39) -- (232,383) ;
\draw [color={rgb, 255:red, 74; green, 144; blue, 226 }  ,draw opacity=1 ]   (227,39) .. controls (228,17) and (257,16) .. (258,40) ;
\draw [color={rgb, 255:red, 208; green, 2; blue, 27 }  ,draw opacity=1 ]   (233,47) -- (412,47) ;
\draw [color={rgb, 255:red, 74; green, 144; blue, 226 }  ,draw opacity=1 ]   (259,55.5) -- (260,373) ;
\draw [color={rgb, 255:red, 74; green, 144; blue, 226 }  ,draw opacity=1 ]   (232,383) .. controls (233,407) and (261,407) .. (260,385) ;
\draw [color={rgb, 255:red, 208; green, 2; blue, 27 }  ,draw opacity=1 ]   (255,273) -- (236.36,273) ;
\draw [color={rgb, 255:red, 208; green, 2; blue, 27 }  ,draw opacity=1 ]   (165,120) -- (218,120) ;
\draw [color={rgb, 255:red, 208; green, 2; blue, 27 }  ,draw opacity=1 ]   (166,140) -- (216,140) ;
\draw [color={rgb, 255:red, 74; green, 144; blue, 226 }  ,draw opacity=1 ]   (373,114) -- (371,295.5) ;
\draw [color={rgb, 255:red, 74; green, 144; blue, 226 }  ,draw opacity=1 ]   (373,114) .. controls (373,95) and (406,96) .. (404,114) ;
\draw [color={rgb, 255:red, 74; green, 144; blue, 226 }  ,draw opacity=1 ]   (371,295.5) .. controls (371,313.5) and (403,312.5) .. (402,296.5) ;
\draw [color={rgb, 255:red, 208; green, 2; blue, 27 }  ,draw opacity=1 ]   (379,119) -- (522,118.5) ;
\draw [color={rgb, 255:red, 208; green, 2; blue, 27 }  ,draw opacity=1 ]   (377,292.84) -- (517,292.5) ;
\draw [color={rgb, 255:red, 208; green, 2; blue, 27 }  ,draw opacity=1 ]   (409,275.79) -- (518,275.5) ;
\draw [color={rgb, 255:red, 208; green, 2; blue, 27 }  ,draw opacity=1 ]   (239,379.5) -- (489,379.5) ;
\draw [color={rgb, 255:red, 208; green, 2; blue, 27 }  ,draw opacity=1 ]   (408,142) -- (519,141.5) ;
\draw [color={rgb, 255:red, 208; green, 2; blue, 27 }  ,draw opacity=1 ]   (232,120) -- (253,120) ;
\draw [color={rgb, 255:red, 208; green, 2; blue, 27 }  ,draw opacity=1 ]   (232,141) -- (253,141) ;
\draw [color={rgb, 255:red, 208; green, 2; blue, 27 }  ,draw opacity=1 ]   (378,141) -- (399,141) ;
\draw [color={rgb, 255:red, 208; green, 2; blue, 27 }  ,draw opacity=1 ]   (224,379) .. controls (54,378.5) and (46,372) .. (45,253) ;
\draw [color={rgb, 255:red, 208; green, 2; blue, 27 }  ,draw opacity=1 ]   (46,149) .. controls (45,57) and (50,48.5) .. (164,48) ;
\draw [color={rgb, 255:red, 208; green, 2; blue, 27 }  ,draw opacity=1 ]   (128.72,252.31) .. controls (129,288) and (133,291) .. (221,292) ;
\draw [color={rgb, 255:red, 208; green, 2; blue, 27 }  ,draw opacity=1 ]   (165,120) .. controls (130,120) and (127.63,123.42) .. (127.63,149.42) ;
\draw [color={rgb, 255:red, 208; green, 2; blue, 27 }  ,draw opacity=1 ]   (160.72,252.8) .. controls (161,275) and (166,274) .. (223,273) ;
\draw  [color={rgb, 255:red, 208; green, 2; blue, 27 }  ,draw opacity=1 ][fill={rgb, 255:red, 208; green, 2; blue, 27 }  ,fill opacity=1 ] (176.09,120) .. controls (176.09,118.35) and (177.41,117.01) .. (179.04,117.01) .. controls (180.68,117.01) and (182,118.35) .. (182,120) .. controls (182,121.65) and (180.68,122.99) .. (179.04,122.99) .. controls (177.41,122.99) and (176.09,121.65) .. (176.09,120) -- cycle ;
\draw  [color={rgb, 255:red, 208; green, 2; blue, 27 }  ,draw opacity=1 ][fill={rgb, 255:red, 208; green, 2; blue, 27 }  ,fill opacity=1 ] (175,140) .. controls (175,138.35) and (176.32,137.01) .. (177.96,137.01) .. controls (179.59,137.01) and (180.91,138.35) .. (180.91,140) .. controls (180.91,141.65) and (179.59,142.99) .. (177.96,142.99) .. controls (176.32,142.99) and (175,141.65) .. (175,140) -- cycle ;
\draw  [draw opacity=0] (526.57,58.26) .. controls (523.09,68.59) and (513.63,76) .. (502.5,76) .. controls (488.42,76) and (477,64.14) .. (477,49.5) .. controls (477,34.86) and (488.42,23) .. (502.5,23) .. controls (513.63,23) and (523.09,30.41) .. (526.57,40.74) -- (502.5,49.5) -- cycle ; \draw  [color={rgb, 255:red, 74; green, 144; blue, 226 }  ,draw opacity=1 ] (526.57,58.26) .. controls (523.09,68.59) and (513.63,76) .. (502.5,76) .. controls (488.42,76) and (477,64.14) .. (477,49.5) .. controls (477,34.86) and (488.42,23) .. (502.5,23) .. controls (513.63,23) and (523.09,30.41) .. (526.57,40.74) ;  
\draw [color={rgb, 255:red, 208; green, 2; blue, 27 }  ,draw opacity=1 ]   (157.63,149.92) .. controls (157,140) and (158,140) .. (166,140) ;
\draw [color={rgb, 255:red, 208; green, 2; blue, 27 }  ,draw opacity=1 ]   (235,293) -- (256,293) ;
\draw [color={rgb, 255:red, 208; green, 2; blue, 27 }  ,draw opacity=1 ]   (267,293.5) -- (365,293.5) ;
\draw [color={rgb, 255:red, 208; green, 2; blue, 27 }  ,draw opacity=1 ]   (541.32,49) -- (479,48) ;
\draw [color={rgb, 255:red, 208; green, 2; blue, 27 }  ,draw opacity=1 ]   (489,379.5) .. controls (630,377.5) and (628,365) .. (627,254) ;
\draw [color={rgb, 255:red, 208; green, 2; blue, 27 }  ,draw opacity=1 ]   (631,152) .. controls (630,55) and (630,50.5) .. (541.32,49) ;
\draw [color={rgb, 255:red, 208; green, 2; blue, 27 }  ,draw opacity=1 ]   (559,255) .. controls (561,291) and (559,292.5) .. (517,292.5) ;
\draw [color={rgb, 255:red, 208; green, 2; blue, 27 }  ,draw opacity=1 ]   (522,118.5) .. controls (556.9,118.5) and (558,126) .. (558,152) ;
\draw [color={rgb, 255:red, 208; green, 2; blue, 27 }  ,draw opacity=1 ]   (530,256) .. controls (530,273) and (530,275.5) .. (518,275.5) ;
\draw [color={rgb, 255:red, 208; green, 2; blue, 27 }  ,draw opacity=1 ]   (527.18,151.92) .. controls (527.81,142) and (526.82,142) .. (518.84,142) ;
\draw [color={rgb, 255:red, 208; green, 2; blue, 27 }  ,draw opacity=1 ]   (364,275.5) -- (267,274.5) ;
\draw [color={rgb, 255:red, 208; green, 2; blue, 27 }  ,draw opacity=1 ]   (397,275.79) -- (378.36,275.79) ;
\draw [color={rgb, 255:red, 74; green, 144; blue, 226 }  ,draw opacity=1 ]   (403,122.85) -- (403,285.76) ;
\draw [color={rgb, 255:red, 208; green, 2; blue, 27 }  ,draw opacity=1 ]   (266,141.5) -- (365,140.5) ;
\draw [color={rgb, 255:red, 208; green, 2; blue, 27 }  ,draw opacity=1 ]   (266,120.5) -- (368,120) ;
\draw [color={rgb, 255:red, 208; green, 2; blue, 27 }  ,draw opacity=1 ]   (474.32,48) -- (412,47) ;
\draw   (35,150) -- (165,150) -- (165,253) -- (35,253) -- cycle ;
\draw   (515,152) -- (645,152) -- (645,255) -- (515,255) -- cycle ;
\draw  [fill={rgb, 255:red, 0; green, 0; blue, 0 }  ,fill opacity=1 ] (332,61.41) .. controls (332,60.63) and (332.61,60) .. (333.36,60) .. controls (334.12,60) and (334.73,60.63) .. (334.73,61.41) .. controls (334.73,62.18) and (334.12,62.81) .. (333.36,62.81) .. controls (332.61,62.81) and (332,62.18) .. (332,61.41) -- cycle ;
\draw  [fill={rgb, 255:red, 0; green, 0; blue, 0 }  ,fill opacity=1 ] (332,81.41) .. controls (332,80.63) and (332.61,80) .. (333.36,80) .. controls (334.12,80) and (334.73,80.63) .. (334.73,81.41) .. controls (334.73,82.18) and (334.12,82.81) .. (333.36,82.81) .. controls (332.61,82.81) and (332,82.18) .. (332,81.41) -- cycle ;
\draw  [fill={rgb, 255:red, 0; green, 0; blue, 0 }  ,fill opacity=1 ] (332,101.41) .. controls (332,100.63) and (332.61,100) .. (333.36,100) .. controls (334.12,100) and (334.73,100.63) .. (334.73,101.41) .. controls (334.73,102.18) and (334.12,102.81) .. (333.36,102.81) .. controls (332.61,102.81) and (332,102.18) .. (332,101.41) -- cycle ;
\draw  [fill={rgb, 255:red, 0; green, 0; blue, 0 }  ,fill opacity=1 ] (316.31,211.41) .. controls (317.09,211.38) and (317.74,211.97) .. (317.76,212.73) .. controls (317.78,213.48) and (317.17,214.11) .. (316.4,214.13) .. controls (315.62,214.16) and (314.97,213.57) .. (314.95,212.82) .. controls (314.93,212.06) and (315.53,211.43) .. (316.31,211.41) -- cycle ;
\draw  [fill={rgb, 255:red, 0; green, 0; blue, 0 }  ,fill opacity=1 ] (296.32,212.04) .. controls (297.1,212.02) and (297.75,212.61) .. (297.77,213.36) .. controls (297.79,214.11) and (297.18,214.74) .. (296.41,214.77) .. controls (295.63,214.79) and (294.98,214.2) .. (294.96,213.45) .. controls (294.94,212.7) and (295.55,212.07) .. (296.32,212.04) -- cycle ;
\draw  [fill={rgb, 255:red, 0; green, 0; blue, 0 }  ,fill opacity=1 ] (276.33,212.68) .. controls (277.11,212.65) and (277.76,213.24) .. (277.78,214) .. controls (277.8,214.75) and (277.19,215.38) .. (276.42,215.4) .. controls (275.64,215.43) and (274.99,214.84) .. (274.97,214.09) .. controls (274.95,213.33) and (275.56,212.7) .. (276.33,212.68) -- cycle ;
\draw  [fill={rgb, 255:red, 0; green, 0; blue, 0 }  ,fill opacity=1 ] (355.31,210.41) .. controls (356.09,210.38) and (356.74,210.97) .. (356.76,211.73) .. controls (356.78,212.48) and (356.17,213.11) .. (355.4,213.13) .. controls (354.62,213.16) and (353.97,212.57) .. (353.95,211.82) .. controls (353.93,211.06) and (354.53,210.43) .. (355.31,210.41) -- cycle ;
\draw  [fill={rgb, 255:red, 0; green, 0; blue, 0 }  ,fill opacity=1 ] (335.32,211.04) .. controls (336.1,211.02) and (336.75,211.61) .. (336.77,212.36) .. controls (336.79,213.11) and (336.18,213.74) .. (335.41,213.77) .. controls (334.63,213.79) and (333.98,213.2) .. (333.96,212.45) .. controls (333.94,211.7) and (334.55,211.07) .. (335.32,211.04) -- cycle ;

\draw (357.5,101.4) node [anchor=north west][inner sep=0.75pt]    {$0$};
\draw (213,23.4) node [anchor=north west][inner sep=0.75pt]    {$0$};
\draw (454,22.4) node [anchor=north west][inner sep=0.75pt]    {$-1$};
\draw (87,192.4) node [anchor=north west][inner sep=0.75pt]    {$B_{p,q}$};
\draw (567,194.4) node [anchor=north west][inner sep=0.75pt]    {$B_{p,q}^{-1}$};
\draw (264,67.4) node [anchor=north west][inner sep=0.75pt]    {$\textcolor[rgb]{0.29,0.56,0.89}{1}$};
\draw (410,159.4) node [anchor=north west][inner sep=0.75pt]    {$\textcolor[rgb]{0.29,0.56,0.89}{q-1}$};
\draw (293,27.4) node [anchor=north west][inner sep=0.75pt]    {$\textcolor[rgb]{0.82,0.01,0.11}{1}$};
\draw (280,98.4) node [anchor=north west][inner sep=0.75pt]    {$\textcolor[rgb]{0.82,0.01,0.11}{q-1}$};
\draw (294,124) node [anchor=north west][inner sep=0.75pt]    {$\textcolor[rgb]{0.82,0.01,0.11}{q}$};
\draw (530,25.4) node [anchor=north west][inner sep=0.75pt]  [color={rgb, 255:red, 74; green, 144; blue, 226 }  ,opacity=1 ]  {$0$};

\end{tikzpicture}

\caption{A Kirby diagram of $A_{p,q}$}
\label{figofdiagramofApq}
\end{figure}

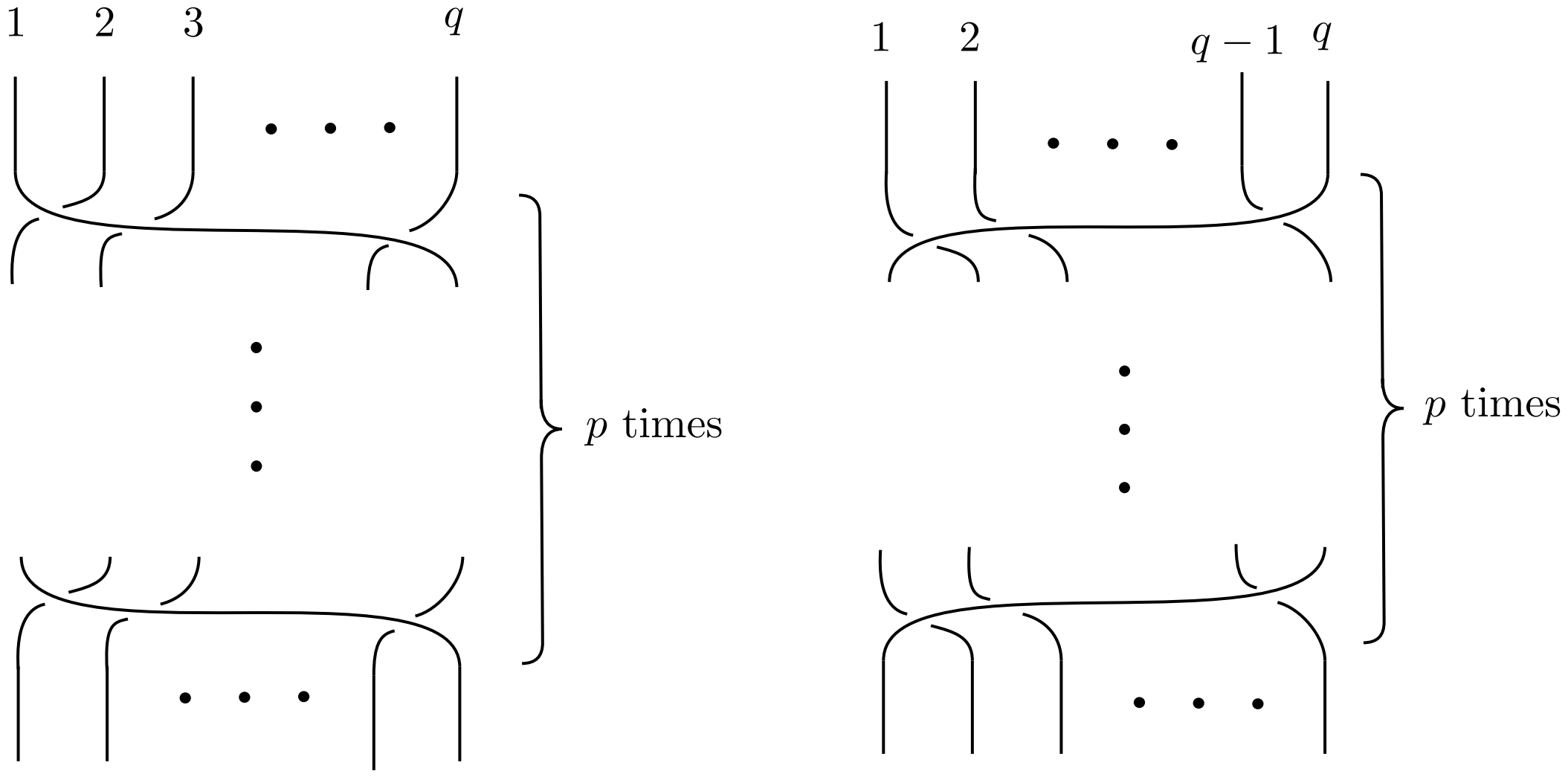
\begin{figure}
\centering

\tikzset{every picture/.style={line width=0.75pt}} 

\begin{tikzpicture}[x=0.75pt,y=0.75pt,yscale=-1,xscale=1]

\draw    (138,49) -- (138,81) ;
\draw    (168,49) -- (168,81) ;
\draw    (198,49) -- (198,81) ;
\draw    (287,49) -- (287,81) ;
\draw  [fill={rgb, 255:red, 0; green, 0; blue, 0 }  ,fill opacity=1 ] (264.35,64.81) .. controls (265.12,64.81) and (265.76,65.41) .. (265.77,66.16) .. controls (265.78,66.92) and (265.15,67.53) .. (264.38,67.54) .. controls (263.6,67.55) and (262.97,66.95) .. (262.96,66.19) .. controls (262.95,65.44) and (263.57,64.82) .. (264.35,64.81) -- cycle ;
\draw  [fill={rgb, 255:red, 0; green, 0; blue, 0 }  ,fill opacity=1 ] (244.35,65.04) .. controls (245.13,65.03) and (245.76,65.64) .. (245.77,66.39) .. controls (245.78,67.14) and (245.16,67.76) .. (244.38,67.77) .. controls (243.6,67.78) and (242.97,67.18) .. (242.96,66.42) .. controls (242.95,65.67) and (243.57,65.05) .. (244.35,65.04) -- cycle ;
\draw  [fill={rgb, 255:red, 0; green, 0; blue, 0 }  ,fill opacity=1 ] (224.35,65.27) .. controls (225.13,65.26) and (225.76,65.86) .. (225.77,66.62) .. controls (225.78,67.37) and (225.16,67.99) .. (224.38,68) .. controls (223.6,68.01) and (222.97,67.4) .. (222.96,66.65) .. controls (222.95,65.9) and (223.57,65.28) .. (224.35,65.27) -- cycle ;
\draw    (139,248) -- (139,280) ;
\draw    (169,248) -- (169,280) ;
\draw    (259,251) -- (259,283) ;
\draw    (288,248) -- (288,280) ;
\draw  [fill={rgb, 255:red, 0; green, 0; blue, 0 }  ,fill opacity=1 ] (235.35,256.81) .. controls (236.12,256.81) and (236.76,257.41) .. (236.77,258.16) .. controls (236.78,258.92) and (236.15,259.53) .. (235.38,259.54) .. controls (234.6,259.55) and (233.97,258.95) .. (233.96,258.19) .. controls (233.95,257.44) and (234.57,256.82) .. (235.35,256.81) -- cycle ;
\draw  [fill={rgb, 255:red, 0; green, 0; blue, 0 }  ,fill opacity=1 ] (215.35,257.04) .. controls (216.13,257.03) and (216.76,257.64) .. (216.77,258.39) .. controls (216.78,259.14) and (216.16,259.76) .. (215.38,259.77) .. controls (214.6,259.78) and (213.97,259.18) .. (213.96,258.42) .. controls (213.95,257.67) and (214.57,257.05) .. (215.35,257.04) -- cycle ;
\draw  [fill={rgb, 255:red, 0; green, 0; blue, 0 }  ,fill opacity=1 ] (195.35,257.27) .. controls (196.13,257.26) and (196.76,257.86) .. (196.77,258.62) .. controls (196.78,259.37) and (196.16,259.99) .. (195.38,260) .. controls (194.6,260.01) and (193.97,259.4) .. (193.96,258.65) .. controls (193.95,257.9) and (194.57,257.28) .. (195.35,257.27) -- cycle ;
\draw    (138,81) .. controls (138,119) and (286,83) .. (287,120) ;
\draw    (168,81) .. controls (168,89) and (162,91) .. (154,93) ;
\draw    (198,81) .. controls (198,89) and (193,95) .. (185,97) ;
\draw    (287,81) .. controls (287,89) and (279,99) .. (271,101) ;
\draw    (137,119) .. controls (136,103) and (141,98) .. (146,97) ;
\draw    (167,120) .. controls (166,104) and (169,103) .. (174,102) ;
\draw    (257,121) .. controls (257,111) and (259,107) .. (264,106) ;
\draw    (140,211) .. controls (140,249) and (287,211) .. (288,248) ;
\draw    (170,211) .. controls (170,219) and (164,221) .. (156,223) ;
\draw    (200,211) .. controls (200,219) and (195,225) .. (187,227) ;
\draw    (289,211) .. controls (289,219) and (281,229) .. (273,231) ;
\draw    (139,249) .. controls (138,233) and (143,228) .. (148,227) ;
\draw    (169,250) .. controls (168,234) and (171,233) .. (176,232) ;
\draw    (259,251) .. controls (259,241) and (261,237) .. (266,236) ;
\draw  [fill={rgb, 255:red, 0; green, 0; blue, 0 }  ,fill opacity=1 ] (220.75,180.4) .. controls (220.75,181.18) and (220.14,181.81) .. (219.38,181.81) .. controls (218.63,181.81) and (218.02,181.18) .. (218.02,180.41) .. controls (218.02,179.63) and (218.63,179) .. (219.38,179) .. controls (220.13,179) and (220.75,179.63) .. (220.75,180.4) -- cycle ;
\draw  [fill={rgb, 255:red, 0; green, 0; blue, 0 }  ,fill opacity=1 ] (220.73,160.4) .. controls (220.73,161.18) and (220.12,161.81) .. (219.37,161.81) .. controls (218.61,161.81) and (218,161.18) .. (218,160.41) .. controls (218,159.63) and (218.61,159) .. (219.36,159) .. controls (220.12,159) and (220.73,159.63) .. (220.73,160.4) -- cycle ;
\draw  [fill={rgb, 255:red, 0; green, 0; blue, 0 }  ,fill opacity=1 ] (220.71,140.4) .. controls (220.71,141.18) and (220.1,141.81) .. (219.35,141.81) .. controls (218.59,141.81) and (217.98,141.18) .. (217.98,140.41) .. controls (217.98,139.63) and (218.59,139) .. (219.35,139) .. controls (220.1,139) and (220.71,139.63) .. (220.71,140.4) -- cycle ;
\draw    (431,277.5) -- (431,246.05) ;
\draw    (461,277.5) -- (461,246.05) ;
\draw    (491,277.5) -- (491,246.05) ;
\draw    (580,277.5) -- (580,246.05) ;
\draw  [fill={rgb, 255:red, 0; green, 0; blue, 0 }  ,fill opacity=1 ] (557.35,261.96) .. controls (558.12,261.96) and (558.76,261.37) .. (558.77,260.63) .. controls (558.78,259.89) and (558.16,259.28) .. (557.38,259.27) .. controls (556.6,259.27) and (555.97,259.86) .. (555.96,260.6) .. controls (555.95,261.34) and (556.57,261.95) .. (557.35,261.96) -- cycle ;
\draw  [fill={rgb, 255:red, 0; green, 0; blue, 0 }  ,fill opacity=1 ] (537.35,261.73) .. controls (538.12,261.74) and (538.76,261.15) .. (538.77,260.41) .. controls (538.78,259.67) and (538.16,259.06) .. (537.38,259.05) .. controls (536.6,259.04) and (535.97,259.64) .. (535.96,260.38) .. controls (535.95,261.12) and (536.57,261.72) .. (537.35,261.73) -- cycle ;
\draw  [fill={rgb, 255:red, 0; green, 0; blue, 0 }  ,fill opacity=1 ] (517.35,261.51) .. controls (518.13,261.52) and (518.76,260.92) .. (518.77,260.18) .. controls (518.78,259.44) and (518.16,258.84) .. (517.38,258.83) .. controls (516.61,258.82) and (515.97,259.41) .. (515.96,260.15) .. controls (515.95,260.89) and (516.57,261.5) .. (517.35,261.51) -- cycle ;
\draw    (432,81.9) -- (432,50.45) ;
\draw    (462,81.9) -- (462,50.45) ;
\draw    (552,78.95) -- (552,47.5) ;
\draw    (581,81.9) -- (581,50.45) ;
\draw  [fill={rgb, 255:red, 0; green, 0; blue, 0 }  ,fill opacity=1 ] (528.35,73.24) .. controls (529.12,73.25) and (529.76,72.65) .. (529.77,71.91) .. controls (529.78,71.17) and (529.16,70.56) .. (528.38,70.56) .. controls (527.6,70.55) and (526.97,71.14) .. (526.96,71.88) .. controls (526.95,72.62) and (527.57,73.23) .. (528.35,73.24) -- cycle ;
\draw  [fill={rgb, 255:red, 0; green, 0; blue, 0 }  ,fill opacity=1 ] (508.35,73.01) .. controls (509.12,73.02) and (509.76,72.43) .. (509.77,71.69) .. controls (509.78,70.95) and (509.16,70.34) .. (508.38,70.33) .. controls (507.6,70.32) and (506.97,70.92) .. (506.96,71.66) .. controls (506.95,72.4) and (507.57,73.01) .. (508.35,73.01) -- cycle ;
\draw  [fill={rgb, 255:red, 0; green, 0; blue, 0 }  ,fill opacity=1 ] (488.35,72.79) .. controls (489.13,72.8) and (489.76,72.21) .. (489.77,71.47) .. controls (489.78,70.73) and (489.16,70.12) .. (488.38,70.11) .. controls (487.61,70.1) and (486.97,70.69) .. (486.96,71.44) .. controls (486.95,72.18) and (487.57,72.78) .. (488.35,72.79) -- cycle ;
\draw    (431,246.05) .. controls (431,208.7) and (579,244.08) .. (580,207.71) ;
\draw    (461,246.05) .. controls (461,238.18) and (455,236.22) .. (447,234.25) ;
\draw    (491,246.05) .. controls (491,238.18) and (486,232.29) .. (478,230.32) ;
\draw    (580,246.05) .. controls (580,238.18) and (572,228.35) .. (564,226.39) ;
\draw    (430,208.7) .. controls (429,224.42) and (434,229.34) .. (439,230.32) ;
\draw    (460,207.71) .. controls (459,223.44) and (462,224.42) .. (467,225.41) ;
\draw    (550,206.73) .. controls (550,216.56) and (552,220.49) .. (557,221.47) ;
\draw    (433,118.27) .. controls (433,80.92) and (580,118.27) .. (581,81.9) ;
\draw    (463,118.27) .. controls (463,110.41) and (457,108.44) .. (449,106.47) ;
\draw    (493,118.27) .. controls (493,110.41) and (488,104.51) .. (480,102.54) ;
\draw    (582,118.27) .. controls (582,110.41) and (574,100.58) .. (566,98.61) ;
\draw    (432,80.92) .. controls (431,96.65) and (436,101.56) .. (441,102.54) ;
\draw    (462,79.94) .. controls (461,95.66) and (464,96.65) .. (469,97.63) ;
\draw    (552,78.95) .. controls (552,88.78) and (554,92.71) .. (559,93.7) ;
\draw  [fill={rgb, 255:red, 0; green, 0; blue, 0 }  ,fill opacity=1 ] (513.75,148.34) .. controls (513.75,147.58) and (513.14,146.96) .. (512.38,146.96) .. controls (511.63,146.96) and (511.02,147.58) .. (511.02,148.34) .. controls (511.02,149.1) and (511.63,149.72) .. (512.38,149.72) .. controls (513.13,149.72) and (513.75,149.1) .. (513.75,148.34) -- cycle ;
\draw  [fill={rgb, 255:red, 0; green, 0; blue, 0 }  ,fill opacity=1 ] (513.73,168) .. controls (513.73,167.24) and (513.12,166.62) .. (512.37,166.62) .. controls (511.61,166.62) and (511,167.23) .. (511,168) .. controls (511,168.76) and (511.61,169.38) .. (512.36,169.38) .. controls (513.12,169.38) and (513.73,168.76) .. (513.73,168) -- cycle ;
\draw  [fill={rgb, 255:red, 0; green, 0; blue, 0 }  ,fill opacity=1 ] (513.71,187.66) .. controls (513.71,186.89) and (513.1,186.28) .. (512.35,186.27) .. controls (511.59,186.27) and (510.98,186.89) .. (510.98,187.66) .. controls (510.98,188.42) and (511.59,189.04) .. (512.35,189.04) .. controls (513.1,189.04) and (513.71,188.42) .. (513.71,187.66) -- cycle ;
\draw   (309,247) .. controls (313.67,246.97) and (315.99,244.63) .. (315.96,239.96) -- (315.57,177.96) .. controls (315.52,171.29) and (317.83,167.94) .. (322.5,167.91) .. controls (317.83,167.94) and (315.48,164.63) .. (315.44,157.96)(315.46,160.96) -- (315.05,95.96) .. controls (315.02,91.29) and (312.68,88.97) .. (308.01,89) ;
\draw   (593,240) .. controls (597.67,239.97) and (599.99,237.63) .. (599.96,232.96) -- (599.57,170.96) .. controls (599.52,164.29) and (601.83,160.94) .. (606.5,160.91) .. controls (601.83,160.94) and (599.48,157.63) .. (599.44,150.96)(599.46,153.96) -- (599.05,88.96) .. controls (599.02,84.29) and (596.68,81.97) .. (592.01,82) ;

\draw (133,24.4) node [anchor=north west][inner sep=0.75pt]    {$1$};
\draw (163,24.4) node [anchor=north west][inner sep=0.75pt]    {$2$};
\draw (193,24.4) node [anchor=north west][inner sep=0.75pt]    {$3$};
\draw (281,24.4) node [anchor=north west][inner sep=0.75pt]    {$q$};
\draw (329,159.4) node [anchor=north west][inner sep=0.75pt]    {$p$ times};
\draw (425,29.4) node [anchor=north west][inner sep=0.75pt]    {$1$};
\draw (455,29.4) node [anchor=north west][inner sep=0.75pt]    {$2$};
\draw (533,30.4) node [anchor=north west][inner sep=0.75pt]    {$q-1$};
\draw (574,29.4) node [anchor=north west][inner sep=0.75pt]    {$q$};
\draw (612,152.4) node [anchor=north west][inner sep=0.75pt]    {$p$ times};

\end{tikzpicture}

\caption{The braids $B_{p,q}$ (left) and $B_{p,q}^{-1}$ (right)}
\label{figofbraidBpq}
\end{figure}

A Kirby diagram of $A_{p,q}$ is shown in Figure~\ref{figofdiagramofApq}. It consists of $q$ dotted circles representing $1$-handles, $q-1$ attaching circles of $2$-handles with framing $0$, and one attaching circle of a $2$-handle with framing $-1$. Here, $B_{p,q}$ and $B_{p,q}^{-1}$ denote the braids shown in Figure~\ref{figofbraidBpq}. 
For the computations below, we label each $1$- and $2$-handle. To distinguish the labels of the $2$-handles from their framing coefficients, the labels are written in blue and the framing coefficients in black.

We first compute the fundamental group of $A_{p,q}$.
For the $2$-handle labeled $i$ $(0\leq i\leq q-1)$, let $c_i$ denote its attaching circle, and for the $1$-handle labeled $j$ $(1\leq j\leq q)$, let $b_j$ denote its dotted circle and the corresponding generator of the fundamental group. Orient all these circles counterclockwise in the diagram.

From Figures~\ref{figofdiagramofApq} and~\ref{figofbraidBpq}, each $c_i$ $(1\leq i\leq q-1)$ intersects $b_i$ and $b_j$, where
\[
j\equiv i+p \pmod q,
\]
exactly once, with
\[
lk(c_i,b_i)=-1,
\qquad
lk(c_i,b_j)=1.
\]
Moreover, $c_0$ intersects only $b_1$, and does so exactly once. 
Reading the attaching circles as words in the generators of the fundamental group, we obtain the following set of relators. 
\begin{equation*}
R=
\left\{
b_i\cdot (b_j)^{-1}
\mid
1\leq i\leq q-1,\ 
j\equiv i+p \pmod q
\right\}
\cup
\{b_1\}.
\end{equation*}
Since $p$ and $q$ are relatively prime, the transformation 
\[ i\mapsto i+p \pmod q \]
is a cyclic permutation of order $q$. 
Thus, these relations imply that \[b_1=\cdots=b_q=1.\]
Therefore,
\[
\pi_1(A_{p,q})=1.
\]

We next compute the homology groups from the handle decomposition. The chain groups are
\begin{align*}
C_0(A_{p,q}) &= \Z h^0,\\
C_1(A_{p,q}) &= \Z h^1_1\oplus \dots \oplus \Z h^1_q,\\
C_2(A_{p,q}) &= \Z h^2_0\oplus \Z h^2_1\oplus \dots \oplus \Z h^2_{q-1},\\
C_k(A_{p,q}) &=0 \qquad (k\geq3).
\end{align*}
Thus it remains to determine the boundary maps $\partial_1$ and $\partial_2$ in the chain complex
\begin{equation*}
0
\xrightarrow{\partial_3}
C_2(A_{p,q})
\xrightarrow{\partial_2}
C_1(A_{p,q})
\xrightarrow{\partial_1}
C_0(A_{p,q})
\xrightarrow{\partial_0}
0.
\end{equation*}

Since there is only one $0$-handle, $\partial_1$ is the zero map. Moreover, since the first homology group with integer coefficients is isomorphic to the abelianization of the fundamental group, we have
\[
H_1(A_{p,q})=0.
\]
It follows that $\partial_2$ is surjective. Since $C_1(A_{p,q})$ and $C_2(A_{p,q})$ have the same rank, $\partial_2$ is an isomorphism. Therefore,
\[
H_2(A_{p,q})=\Ker\partial_2=0.
\]
Hence $A_{p,q}$ is contractible. \qed

We now record the following property of the Kirby diagram of $A_{p,q}$.

\begin{prop}\label{handlecancelofApq}
The Kirby diagram of $A_{p,q}$ shown in Figure~\ref{figofdiagramofApq} can be simplified by producing a canceling pair, thereby reducing the numbers of $1$- and $2$-handles by one each, as follows.

\begin{enumerate}
\item If necessary, interchange the coordinates so that the smaller of $p$ and $q$ is the exponent of $y$. Alternatively, first cancel as many canceling pairs as are already visible in the diagram.

\item Isotope the dotted circles so as to remove the braids $B_{p,q}$ and $B_{p,q}^{-1}$ from the diagram.

\item Let $k$ be the label of the dotted circle intersecting the attaching circle with framing $-1$. For each attaching circle with framing $0$ that links the dotted circle labeled $k$, slide it first over the attaching circle with framing $-1$ and then over the dotted circle labeled $k$, so as to remove the intersection.

\item Repeating Step~3 removes all such intersections. The attaching circle with framing $-1$ and the dotted circle labeled $k$ then form an isolated canceling pair, which can be canceled.
\end{enumerate}
\end{prop}

\begin{figure}
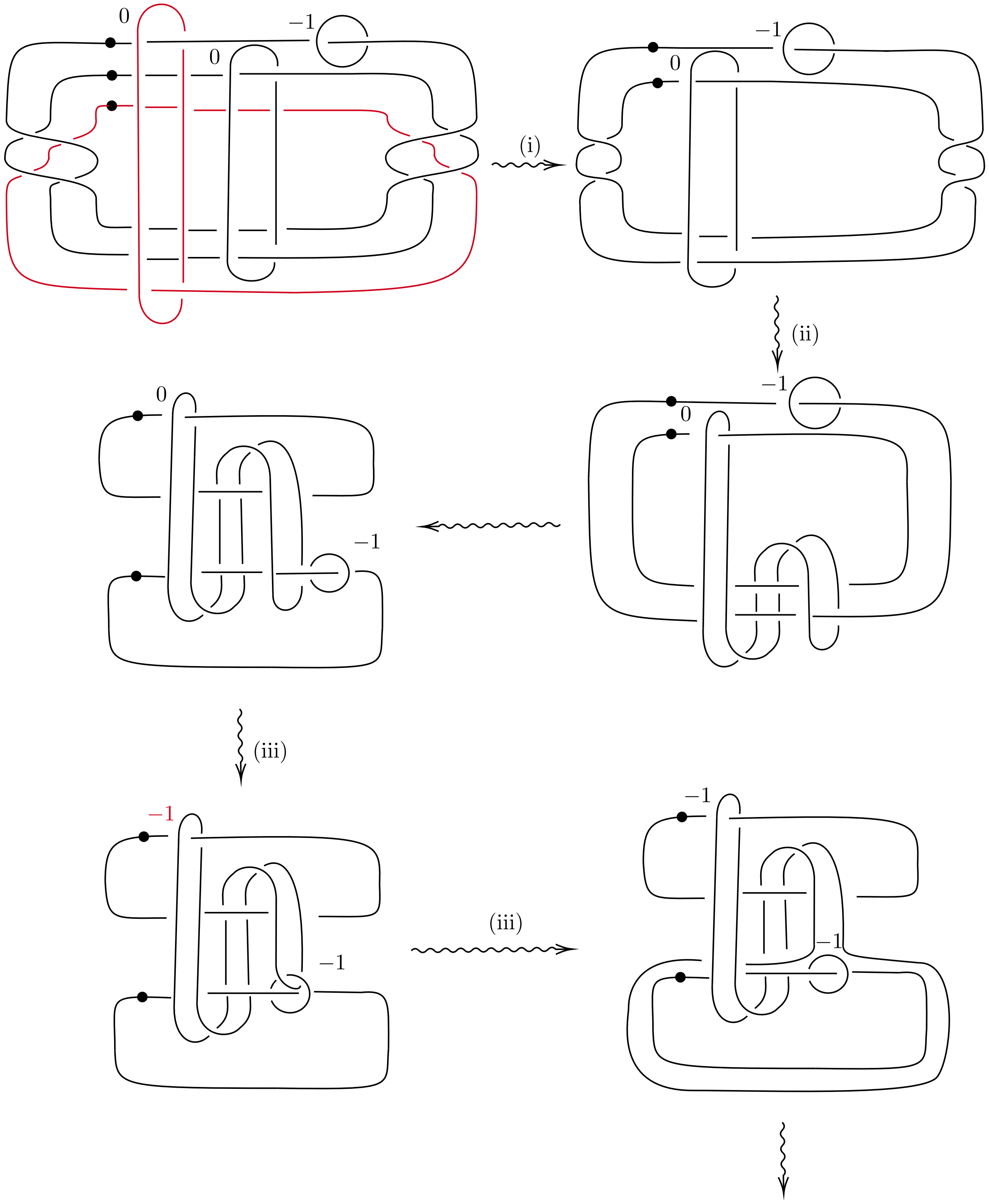

\centering

\tikzset{every picture/.style={line width=0.75pt}} 


\caption{Handle cancellation for $A_{2,3}$ (first half)}
\label{cancelof23first}
\end{figure}

\begin{figure}
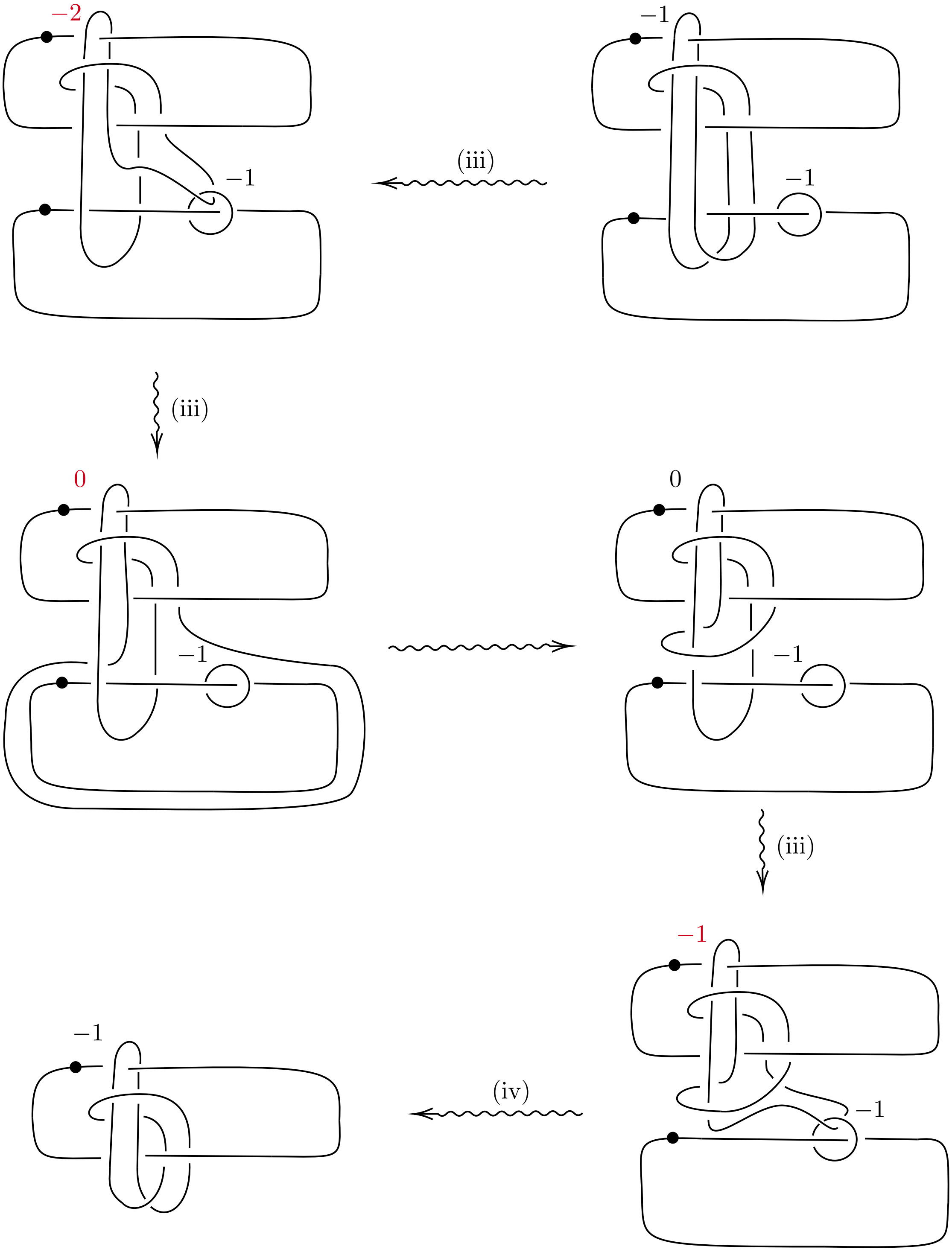

\centering

\tikzset{every picture/.style={line width=0.75pt}} 

%

\caption{Handle cancellation for $A_{2,3}$ (continued)}
\label{cancelof23second}
\end{figure}

Figures~\ref{cancelof23first} and~\ref{cancelof23second} illustrate the handle-cancellation procedure for $A_{2,3}$. For clarity, several additional isotopies are included between the steps described in Proposition~\ref{handlecancelofApq}.

\section{Future Problems}

\subsection{Simplifying Kirby diagrams}


In this paper, we have obtained Kirby diagrams of the tom Dieck--Petrie surfaces $A_{p,q}$ regarded as contractible $4$-manifolds. It is natural to investigate possible connections between compact handlebodies associated with these surfaces and known contractible $4$-manifolds, such as corks. In order to investigate such connections, it is desirable to have Kirby diagrams that are as simple as possible.

The Kirby diagrams of $A_{p,q}$ constructed by the method of Theorem~\ref{main1} can be simplified by the procedure in Proposition~\ref{handlecancelofApq}, reducing the numbers of $1$- and $2$-handles by one each. However, it would be preferable to obtain descriptions using even fewer handles.

\begin{prob}
How far can the numbers of $1$- and $2$-handles in the Kirby diagrams of $A_{p,q}$ given by Theorem~\ref{main1} be reduced?
\end{prob}

On the other hand, \cite{tomdieckpetrie} shows that $A_{p,q}$ is not isomorphic to $\C^2$ as an algebraic surface. Combined with a result of Ramanujam \cite{ramanujam}, this implies that $A_{p,q}$ is not diffeomorphic to $\R^4$. Hence any Kirby diagram of $A_{p,q}$ must contain at least one $1$-handle and at least one $2$-handle. In this sense, a Kirby diagram consisting of exactly one $1$-handle and one $2$-handle would be optimal.

\begin{figure}
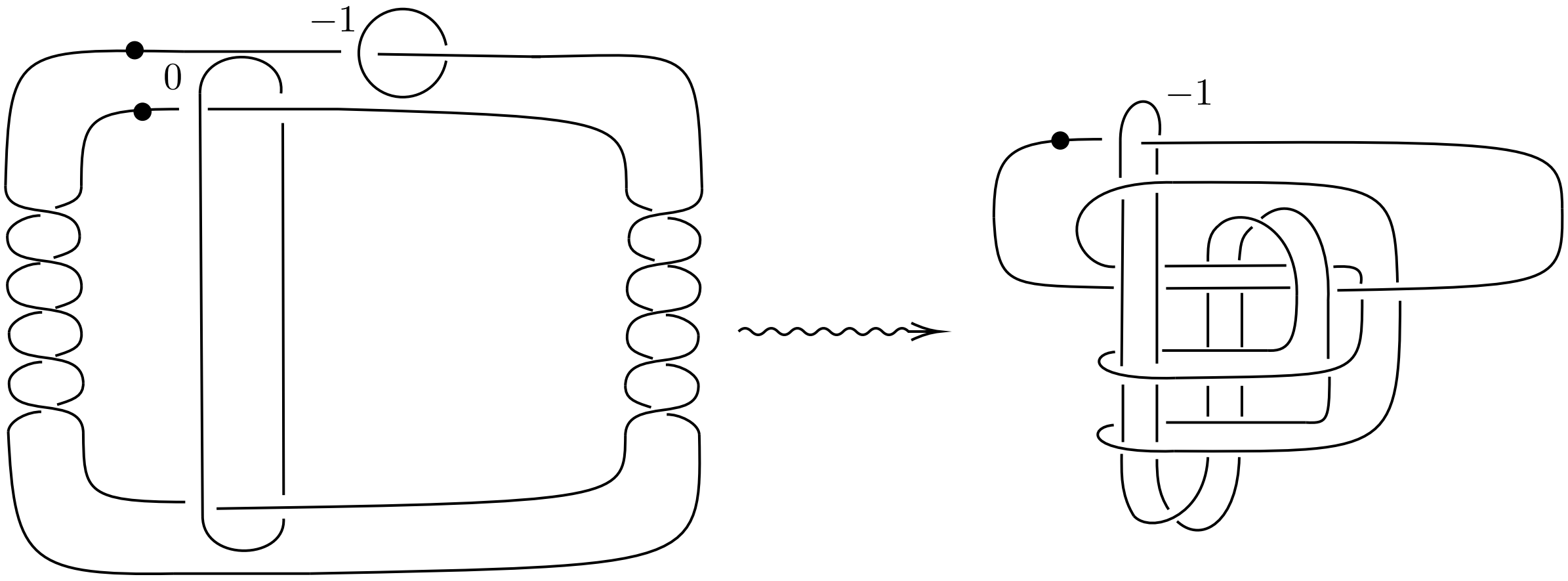

\centering

\tikzset{every picture/.style={line width=0.75pt}} 



\caption{Handle cancellation for $A_{5,2}$}
\label{cancelof52}
\end{figure}

\begin{figure}
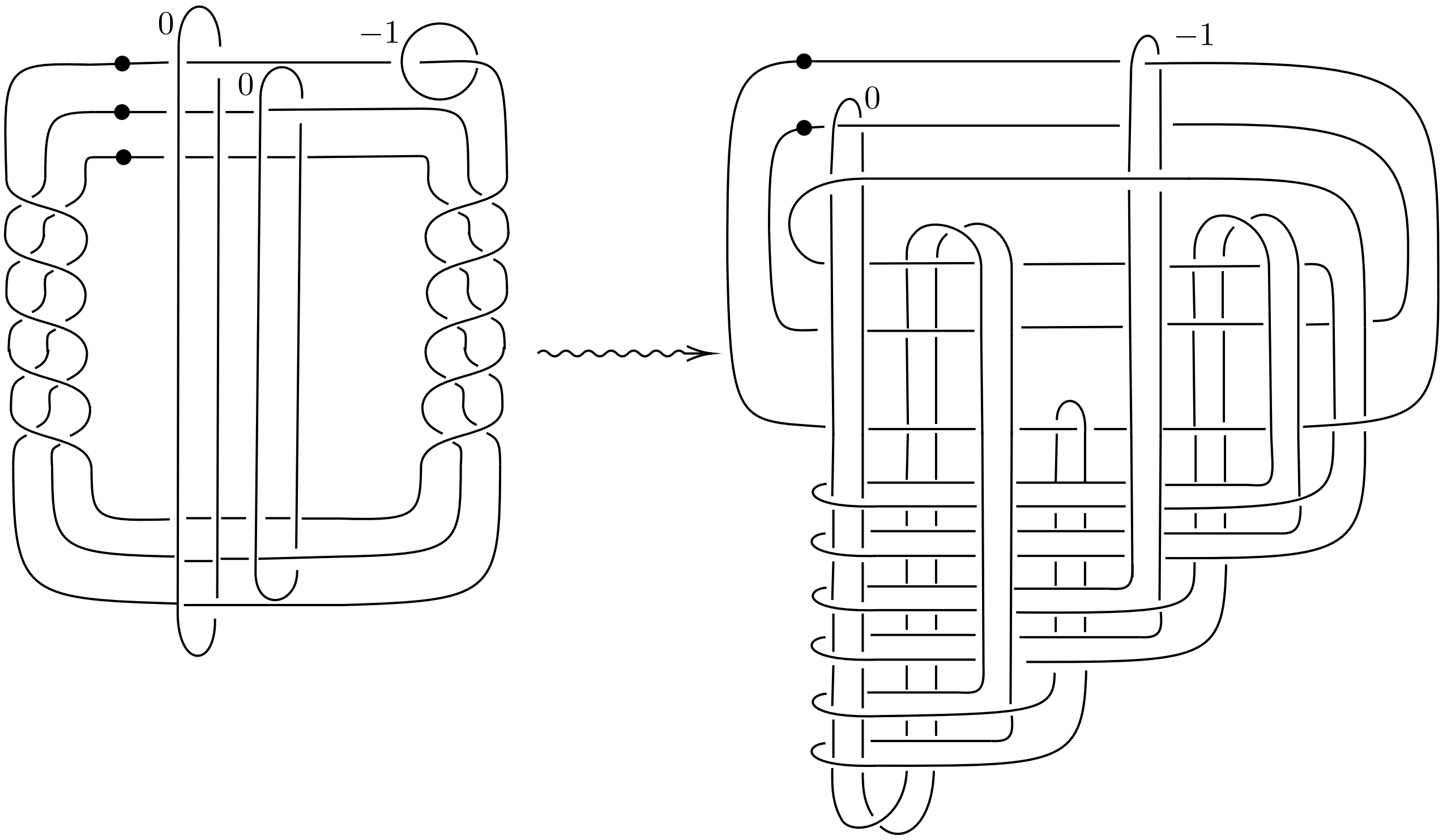


\centering

\tikzset{every picture/.style={line width=0.75pt}} 

%

\caption{Handle cancellation for $A_{5,3}$}
\label{cancelof53}
\end{figure}

For example, such descriptions have been obtained for $A_{2,3}$ as in Figures~\ref{cancelof23first} and~\ref{cancelof23second}, and for $A_{5,2}$ as in Figure~\ref{cancelof52}. For $A_{5,3}$, the description in Figure~\ref{cancelof53} has been obtained, but there still remains the possibility of further handle cancellation.

\subsection{Exotic Stein structures on $\R^6$}

We call a Stein structure $(J,\phi)$ on $\R^{2n}$ exotic if the associated symplectic manifold $(\R^{2n},-dJ^*d\phi)$ cannot be symplectically embedded into $(\R^{2n},\omega_{st})$.

McLean \cite{mclean} constructed countably infinitely many exotic Stein structures of finite type on $\R^{2n}$ for $n\geq 4$ using Kaliman modifications (Example~\ref{mcleanexotic}). In his doctoral thesis \cite{mcleanthesis}, he also constructed exotic Stein structures of non-finite type on $\R^6$ using Kaliman modifications.

On the other hand, Abouzaid and Seidel \cite{abouzaidseidel} constructed infinitely many pairwise distinct Stein structures of finite type on $\R^6$. Their construction is based on Lefschetz fibrations and Weinstein handle attachments, and is closely related in spirit to Kaliman modifications. However, unlike Kaliman modifications, their construction is carried out in the symplectic category and does not provide explicit descriptions of the resulting Stein manifolds as algebraic varieties. It is therefore natural to seek finite-type exotic Stein structures on $\R^6$ arising directly from Kaliman modifications.

Let $p,q,r\geq 2$ be pairwise coprime integers, and let $a$ be a smooth point of the hypersurface
$F=\{x^p+y^q+z^r=0\}\subset\mathbb C^3$.
Set
\[
A_{p,q,r}:=\kalmod(\mathbb C^3,F,a).
\]
The first author \cite{akagawa} proved that $A_{p,q,r}$ is a finite-type Stein manifold diffeomorphic to $\mathbb R^6$, using the result stated as Theorem~\ref{kaliman2handle} in this paper. This naturally leads to the following question.

\begin{prob}
Are the Stein structures on $A_{p,q,r}$ exotic?
\end{prob}

Symplectic homology is an invariant of Liouville manifolds, including finite-type Stein manifolds, and its algebraic properties can be used to distinguish symplectic structures. In \cite{mclean}, McLean established the exoticity of his Stein structures by comparing idempotents in symplectic homology. 
It is therefore natural to ask whether a similar method can be used to establish the exoticity of the Stein structures on $A_{p,q,r}$. At present, however, the necessary computations remain to be carried out.

\section*{Acknowledgements}
The second author is supported by JSPS KAKENHI 25K06968 and 25K24558. 
The third author is supported by JSPS KAKENHI 25K23326.

\section*{Tool Use}
The authors used ChatGPT (OpenAI) to assist with English-language editing and to review the clarity and consistency of the mathematical exposition. All suggested revisions were reviewed by the authors, who take full responsibility for the mathematical content of this paper.

\bibliographystyle{amsplain}

\begin{thebibliography}{10}
\bibitem{abouzaidseidel}
M.~Abouzaid, P.~Seidel, {\it Altering symplectic manifolds by homologous recombination}, arXiv:1007.3281 (2010). 
\bibitem{akagawa}
M.~Akagawa, {\it Kaliman modifications and handle attachments}, Hokkaido University (2024), Master's Thesis (Japanese). 
\bibitem{tomdieckpetrie} 
T.~tom Dieck, T.~Petrie, {\it Contractible affine surfaces of Kodaira dimension one}, Japan J.\ Math. {\bf 16} (1990), 147--169.
\bibitem{dimca}
A.~Dimca, {\it Singularities and topology of hypersurfaces}, Universitext, Springer-Verlag (1992).
\bibitem{gompfstipsicz} 
R.~E.~Gompf, A.~I.~Stipsicz, {\it 4-manifolds and Kirby calculus}, Grad. Stud. in Math., {\bf 20}, AMS, Providence, RI, (1999).
\bibitem{kaliman} S.~Kaliman, {\it Exotic analytic structures and Eisenman intrinsic measures}, Israel J.\ Math. {\bf 88} (1994), 411--423.
\bibitem{mcleanthesis} M.~McLean, {\it The symplectic topology of Stein manifolds}, University of Cambridge (2008), Doctoral Thesis.
\bibitem{mclean} M.~McLean, {\it Lefschetz fibrations and symplectic homology}, Geometry \& Topology, {\bf 13} (2009), 1877--1944.
\bibitem{neumannraymond} 
W.~Neumann, F.~Raymond, {\it Seifert manifolds, plumbing, $\mu$-invariant and orientation reversing maps}, Lecture Notes in Math., {\bf 664}, Springer-Verlag (1978), 163--196. 
\bibitem{ramanujam} 
C.~P.~Ramanujam, {\it A topological characterisation of the affine plane as an algebraic variety}, Ann. of Math. {\bf 94}, no. 1 (1971), 69--88.
\bibitem{sugawara} 
S.~Sugawara, {\it Handle decompositions and Kirby diagrams for the complements of plane algebraic curves}, arXiv:2306.10519 (2023).
\end{thebibliography}

\end{document}